\documentclass[11pt,reqno]{amsart}
\usepackage[a4paper,textwidth=154mm,textheight=230mm,centering,headheight=14pt,headsep=14pt]{geometry}
\usepackage[T1]{fontenc}
\usepackage{lmodern,amsmath,amssymb,mathtools}
\usepackage{microtype}
\usepackage[bookmarksnumbered,hidelinks]{hyperref}
\hypersetup{pdftitle={The circular maximal operator on the first Heisenberg group},
 pdfsubject={Harmonic analysis},pdfkeywords={Heisenberg group, maximal functions, cone square function}}
\newtheorem{theorem}{Theorem}[section]
\newtheorem{prop}[theorem]{Proposition}
\newtheorem{lemma}[theorem]{Lemma}
\newtheorem{cor}[theorem]{Corollary}
\newtheorem*{intervallemma}{Sublevel lemma on an interval}
\numberwithin{equation}{section}
\newcommand{\R}{\mathbb R}
\providecommand{\C}{}
\renewcommand{\C}{\mathbb{C}}
\newcommand{\HH}{\mathbb H^1}
\newcommand{\om}{\omega}
\newcommand{\dd}{\,d}
\newcommand{\ind}{\mathbf 1}
\newcommand{\cM}{\mathcal M}
\newcommand{\cH}{\mathcal H}
\newcommand{\cC}{\mathcal C}
\newcommand{\cE}{\mathcal E}
\newcommand{\cB}{\mathcal B}
\newcommand{\ls}{\lesssim_{\!*}}
\newcommand{\gs}{\gtrsim_{\!*}}
\newcommand{\negl}{O_J(L^{-J})}
\newcommand{\trans}{\mathsf t}
\DeclareMathOperator{\supp}{supp}
\DeclareMathOperator{\dist}{dist}
\allowdisplaybreaks[2]
\begin{document}
\title[The circular maximal operator on the first Heisenberg group]
 {The circular maximal operator on the first Heisenberg group}
\author{Wenjuan Li, Manli Song, Hongqiang Wang, and Huiju Wang}
\thanks{This work is supported by the National Key R\&D Program of China
(No.~2023YFA1010800) and the National Natural Science Foundation of China
(Nos.~12301113 and 12271435).}

\makeatletter
\@ifundefined{subjclassname@2020}{%
  \@namedef{subjclassname@2020}{\textup{2020} Mathematics Subject Classification}}{}
\makeatother

\begin{abstract}
We prove that the Nevo--Thangavelu circular maximal operator on the
first Heisenberg group $\mathbb{H}^{1}$ is bounded on $L^p(\mathbb{H}^{1})$ if and only
if $2<p\le\infty$.  The sharp range on $\mathbb H^n$ was established
in 2004 for every $n\ge2$. On $\mathbb{H}^{1}$, even a bound for a single
finite exponent had remained open without a radiality assumption.

The proof uses the two families of planes on a cone of signature
$(2,2)$. One family corresponds to short arcs. The other leads
to an incidence relation between marked circles and points equipped
with a horizontal covector. We show that three successive changes
of circle give an endpoint map of full rank almost everywhere and
deduce a power saving in a local fourth moment estimate. We also
obtain the sharp range for dilates of real analytic convex plane
curves of positive curvature enclosing the origin.
\end{abstract}
\maketitle
\markboth{The circular maximal operator on the first Heisenberg group}
{The circular maximal operator on the first Heisenberg group}

\section{Introduction}\label{sec:intro}

\subsection{The circular maximal problem}

In 1997 Nevo and Thangavelu \cite{NT} introduced spherical averages
over the horizontal layer of the Heisenberg group in their work on
pointwise ergodic theorems. On $\mathbb H^n$, $n\ge2$, they proved
an $L^p$ estimate for the associated maximal operator when
$p>(2n-1)/(2n-2)$. In 2004 M\"uller and Seeger \cite{MS} and,
independently, Narayanan and Thangavelu \cite{NaT} obtained the
sharp range $p>2n/(2n-1)$ for every $n\ge2$.

When $n=1$ the horizontal spheres are circles. We identify
$\HH$ with $\C\times\R$ and use the group law
\[
 (x,u)(y,v)=(x+y,u+v+\om(x,y)),\qquad
 \om(x,y)=\tfrac12\operatorname{Im}(x\overline y).
\]
Haar measure is Lebesgue measure. Let $\sigma$ denote normalized
arclength measure on the unit circle $S^1\subset\C$. For
$X=(x,u)\in\HH$ and $r>0$, define
\begin{equation}\label{avg}
 A_r f(X)=\int_{S^1} f\bigl(X(rz,0)\bigr)\dd\sigma(z),\qquad
 \cM f(X)=\sup_{r>0} A_r|f|(X).
\end{equation}
Our convention for convolution is
$f*\mu(X)=\int f(XY^{-1})\dd\mu(Y)$. With $\sigma_r$ the image
of $\sigma$ under $z\mapsto(rz,0)$, we have $A_rf=f*\sigma_r$,
since inversion preserves $\sigma_r$.
The curve of integration lies in the plane $v=u+\om(x,y)$ and
projects onto the Euclidean circle $|y-x|=r$. All the circles about
a given $X$ lie in the same plane, but the slope of this plane
depends on $x$. This prevents a direct application of Bourgain's
planar circular maximal theorem \cite{Bourgain} on parallel slices.

Beltran, Guo, Hickman and Seeger \cite[Theorem~1.1]{BGHS} proved
that $\|\cM f\|_p\le C_p\|f\|_p$ for $p>2$ under the assumption
of horizontal rotation invariance,
\[
 f(e^{i\alpha}x,u)=f(x,u)\qquad(\alpha\in\R).
\]
For these Heisenberg radial functions, J.~Lee and S.~Lee \cite{LL}
subsequently obtained $L^p$ to $L^q$ estimates for the supremum
over $1<r<2$ and gave another proof of the global bound.

For more than two decades after the theorem for $n\ge2$, it
remained open whether $\cM$ was bounded on all of $L^p(\HH)$
for even one finite $p$.
Ryu and Seeger \cite[\S7.1]{RS} singled out this question as the
model problem in horizontal dimension $d=2$. In the perturbed problem
of M\"uller and Seeger \cite{MS} and Ryu \cite[\S1]{Ryu}, the
averaging surface lies in the graph of a linear map $\Lambda$ into
the central layer. Group dilation sends $(z,\Lambda z)$ to
$(rz,r^2\Lambda z)$. In the convention of \eqref{avg} the point of
evaluation would therefore be
\[
 (x+rz,u+r\om(x,z)+r^2\Lambda z).
\]
The term $r\om(x,z)$ comes from left translation and is present
even for $\Lambda=0$. In \eqref{avg} we have $(d,m)=(2,1)$ and
$\Lambda=0$. The boundedness theorems \cite[Theorems~1.2 and~1.3]{Ryu}
assume $d\ge4$ and $\Lambda\ne0$. Ryu explicitly records the
unresolved horizontal case in \cite[\S1]{Ryu}. Our main theorem
gives its sharp range for circles without a symmetry assumption.

\begin{theorem}\label{main}
Let $1\le p\le\infty$. The inequality
\begin{equation}\label{mainbound}
 \|\cM f\|_{L^p(\HH)}\le C_p\|f\|_{L^p(\HH)}
\end{equation}
holds if and only if $p>2$.
\end{theorem}

To see the necessity of $p>2$, take
\[
 f(y,v)=
 \begin{cases}
 (|y|\log(1/|y|))^{-1} & \text{if }0<|y|<1/4,\ |v|\le4,\\
 0 & \text{otherwise}.
 \end{cases}
\]
Then $f\in L^p(\HH)$ for
$1\le p\le2$. If $1<|x|<2$ and $|u|<1$, the circle of radius $|x|$
about $(x,u)$ passes through $(0,u)$. Near this point, $|y|$ is
comparable to the angular distance $t$ from the point of passage.
The average therefore dominates a positive multiple of the divergent
integral $\int_0^{1/8} (t\log(1/t))^{-1}\dd t$. The $L^\infty$ bound is
immediate. For sufficiency we first take $f$ smooth and compactly
supported. We address the choice of representative in
Section~\ref{sec:global}.

\subsection{Outline of the proof for circles}

The difficulty in dimension two is already apparent on one interval
of radii, say $1\le r\le2$. Write $q=r^2/4$ and let $\lambda,\tau$
be the frequencies dual to $u,q$, respectively. For a dyadic piece $F$ of the
averages with $|\tau|\sim|\lambda|\sim L$, \eqref{basic} gives
$\|F\|_{L^2(\HH\times\R)}^2\lesssim L^{-1}\|f\|_2^2$.
Taking the supremum in $q$ by the one-dimensional Bernstein
inequality costs a factor of $L$ in the squared norm. The two
powers cancel. The restricted fourth moment in Proposition~\ref{local}
provides the extra decay needed to sum over $L$.
Here and throughout, $A\sim B$ means $C^{-1}B\le A\le CB$ for
some constant $C\ge1$ independent of the scales.

\smallskip
\noindent\emph{The two families of planes.}
At fixed $(\lambda,\tau)$ the horizontal phase is
\[
 \lambda\om(x,y)-\tfrac14\tau|x-y|^2.
\]
At a point with $y-x=re^{i\theta}$ its $x$-gradient $\zeta$ satisfies
\[
 2\zeta-i\lambda x=r e^{i\theta}(\tau+i\lambda).
\]
Freeze $x,r$ and set $z=(2\zeta-i\lambda x)/(rL)$,
$w=(\tau+i\lambda)/L$. The identity above places $(z,w)$ on the
cone $\cC=\{(z,w)\in\C^2:|z|=|w|\}$ of signature $(2,2)$.
J.~Kim \cite{Kim} had already identified this cone in the study
of the circular maximal function on $\HH$. He subsequently withdrew
the preprint, reporting an error in the main theorem. Our argument
uses no estimate from that paper.

The cone contains two families of real planes,
\[
 z=e^{i\theta}w,\qquad z=e^{i\gamma}\bar w,\qquad
 \gamma=\theta+2\arg w.
\]
Restricting $\theta$ to a short interval gives a gain proportional
to the length of the corresponding arc. For the second family, even
at fixed $\gamma$ the point of integration can travel along a long
arc as $\arg w$ varies. In Sections~\ref{sec:incidence}--\ref{sec:endpoint}
we use $\gamma$ to mark each circle. We show that concentration
near a plane of the second family would force the averages to be
large on too many distinct marked circles.

Suppose that the fourth moment estimate fails along a sequence
$L\to\infty$. The multilinear restriction estimate of Bennett,
Carbery and Tao \cite{BCT} rules out concentration in four
transverse directions. A transverse hyperplane section of $\cC$
is a cone in $\R^3$, where we use the square function theorem
of Guth, Wang and Zhang \cite{GWZ}. A tangent hyperplane meets
$\cC$ in a plane of each family. After the short arcs have been
discarded, we rescale a neighbourhood of the second plane by a
linear map preserving $\cC$. Iteration leaves intervals of length
$h=L^{-9/20}$ in $\gamma$ (Proposition~\ref{narrow}).

\smallskip
\noindent\emph{Changing circles.}
Mark a circle by the angle $\gamma$. When $\lambda\ne0$, fixing
$\phi=\arg(\tau+i\lambda)$ and a marked circle $(x,u,r,\gamma)$
determines a point $(y,v)$ on it and a normalized horizontal
covector $p\in\C$ at that point. Conversely, $(y,v,p)$ and $\phi$
determine the marked circle, by \eqref{inc} and \eqref{back}.
Both spaces have dimension five. We divide them into cells of
side $h$ and join incident cells. Large values of the averages
and almost orthogonality give a subgraph with many distinct choices
of $\phi$ at each vertex but at most $L^{3+o(1)}h^2$ cells of
marked circles (Lemma~\ref{prune}).

Starting with one marked circle, pass to a point and covector and
then choose another marked circle incident to the same pair. Three
such changes depend on six angles. The resulting map to the space
of marked circles has rank five almost everywhere. A quantitative
form of this assertion forces the endpoints to occupy volume at
least $L^{-o(1)}$, whereas the number of cells bounds that volume by
\[
 L^{3+o(1)}h^7=L^{-3/20+o(1)}.
\]
This contradiction proves the local estimate. For $h=L^{-\beta}$
the volume comparison requires $\beta>3/7$, while frequency
localization requires $\beta<1/2$. Section~\ref{sec:global} passes from the local estimate
to the supremum over all radii and completes the proof of
Theorem~\ref{main}.

\subsection{Extensions in horizontal dimension two}\label{intro:extensions}

The general problem on two-step groups allows both the group law
and the averaging surface to vary. For groups of M\'etivier type
with horizontal dimension $d\ge4$, M\"uller and Seeger \cite{MS}
proved the sharp maximal estimate for smooth convex hypersurfaces
of nonvanishing curvature. Ryu and Seeger \cite[Theorem~1.1]{RS}
removed the nondegeneracy hypothesis on the group law and obtained
the range $p>d/(d-1)$ for all $d\ge3$.

We return to $d=2$. Here the alternating forms in the group law
are all proportional. In the nonabelian case a change of central
coordinates splits off a copy of $\HH$ with the remaining central
coordinates as parameters. This reduction leaves the averaging
curve unchanged. Let $\Sigma$ be the boundary of a
bounded convex domain in $\R^2$ containing the origin in its
interior. With $\mu_\Sigma$ denoting normalized arclength, put
\[
 A_r^\Sigma f(X)=\int_\Sigma f\big(X(rv,0)\big)\dd\mu_\Sigma(v),
 \qquad \cM_\Sigma f(X)=\sup_{r>0} A_r^\Sigma |f|(X).
\]
Here the measure in the convolution is supported on $-r\Sigma$.
Thus replacing $\Sigma$ by $-\Sigma$ gives precisely \cite[(1.3)]{RS}.
For a positive averaging measure, $\sup_r |A_r^\Sigma f|$ is bounded
by $\cM_\Sigma f$ and the two coincide on nonnegative functions.
This accounts for the absolute value in \cite[(1.4)]{RS}.

\begin{theorem}\label{curves}
Suppose that $\Sigma$ is real analytic and has everywhere positive
curvature. For $1\le p\le\infty$ the estimate
\[
 \|\cM_\Sigma f\|_{L^p(\HH)}
       \le C_{p,\Sigma}\|f\|_{L^p(\HH)}
\]
holds if and only if $p>2$.
\end{theorem}

The proof in Section~\ref{sec:curves} explains why the circle plays
a special role in this larger class. Given a hyperplane $H$ through
the origin in frequency space, we project onto $H$ those points
of the frequency cone whose normals lie in $H$. A curvature
estimate for the resulting surface permits a trilinear restriction
argument. Lemma~\ref{cv:exception} identifies precisely the curves
for which the curvature can degenerate along an entire arc.
They are the ellipses centred at the origin.

For such an ellipse $\Sigma=M S^1$, the map
\[
 \Phi_M(x,u)=(Mx,(\det M)u)
\]
is an automorphism of $\HH$, since
$\om(Mx,My)=(\det M)\om(x,y)$. The pullback of $\mu_\Sigma$
has density bounded above and below by positive constants with
respect to $\sigma$. Hence
\[
 (\cM_\Sigma f)\circ\Phi_M \sim_M \cM(f\circ\Phi_M).
\]
Thus Theorem~\ref{main} supplies exactly the case left out by
the projection argument. Even a translation of $S^1$ by a vector
$c$ with $0<|c|<1$ changes the situation. The circle $r(c+S^1)$
has centre $rc$, which moves with $r$. The projection estimate
then holds and persists under small $C^9$ perturbations of the
curve (Corollary~\ref{perturb}). The case of arbitrary smooth
convex curves of positive curvature remains open.

For necessity, use the same function as in the proof of sharpness
for circles. Write $j(rv)=r$ for $v\in\Sigma$ and $r>0$. When
$1<j(-x)<2$ and $|u|<1$, the translate of $j(-x)\Sigma$ by
$(x,u)$ passes through $(0,u)$. Near this point the horizontal
distance to the origin is comparable to arclength along the
curve, so the integral diverges as before.

We conclude with the reduction for the groups in \cite[(1.1)]{RS}.

\begin{cor}\label{general}
On $\R^2\times\R^m$ let
\[
 (x,u)(y,v)=(x+y,u+v+B(x,y)),
\]
where $B$ is alternating and bilinear with values in $\R^m$.
For every $\Sigma$ as in Theorem~\ref{curves}, including $S^1$,
the horizontal maximal operator $\cM_\Sigma$ is bounded on $L^p$
for $2<p<\infty$. The same assertion holds for the curves in
Corollary~\ref{perturb}.
\end{cor}
\begin{proof}
Write $B(x,y)=\om(x,y)b$ for a fixed vector $b\in\R^m$. If $b\ne0$,
take $b$ as the first vector of a basis of $\R^m$ and apply the
estimate on $\HH$ on each slice in the remaining coordinates.
If $b=0$, it suffices to prove the planar estimate. For the circle
this is Bourgain's theorem \cite{Bourgain}. For any of the curves
under consideration, apply the estimate on $\HH$ to
$g(y)\ind_{[-B_0,B_0]}(v)$ with
$B_0>2A^2\max_{z\in\Sigma}|z|$. For $|x|,r\le A$ and $|u|\le B_0/2$
the averages agree with the planar averages of $g$, since
$|r\om(x,z)|\le A^2|z|/2$. Denote the planar maximal function
restricted to $0<r\le A$ by $M_{\Sigma,A}^{\rm pl}$. For finite $p$
integration in $u$ gives
\[
 B_0\int_{|x|\le A}|M_{\Sigma,A}^{\rm pl}g(x)|^p\dd x
       \le 2B_0 C_{p,\Sigma}^p\|g\|_{L^p(\R^2)}^p.
\]
Cancel $B_0$ for each $A$. The resulting estimate is independent
of its choice. Monotone convergence as $A\to\infty$ removes both
truncations. Apply this bound on each central slice and use Fubini.
\end{proof}

\section{Preliminaries}\label{sec:pre}
We use $\widehat f(\xi)=\int e^{-ix\cdot\xi}f(x)\dd x$ and indicate
partial transforms by subscripts. Vectors in $\C$ are real
two-dimensional vectors, so multiplication by $i$ is counterclockwise
rotation through $\pi/2$. Angular distances are taken modulo $2\pi$.
A cutoff at scale $b$ is a smooth function whose derivatives of order
$k$ are bounded by $C_k b^{-k}$. An angular cutoff of width $b$
is also supported on an arc of length $O(b)$, with all constants
independent of $b$. We take all partitions of unity
nonnegative, with bounded overlap. A dilation of a cube has the same
centre as the cube.

We will use the following elementary kernel bound. Suppose $m$ is
supported in a fixed ball of $\R^k$, $k\le4$, and
$\|\partial^\alpha m\|_\infty\le B$ for $|\alpha|\le 6$.
Applying $(1-\Delta)^3$ under the inverse transform gives
$|\check m(y)|\lesssim B(1+|y|)^{-6}$. For an invertible real
matrix $A$ and a vector $\xi_0$ the symbol $m(A^{-1}(\xi-\xi_0))$
has kernel
\begin{equation*}
 |\det A|e^{i y\cdot\xi_0}\check m(A^\trans y),
 \qquad \big\||\det A|\check m(A^\trans\cdot)\big\|_1\lesssim B.
\end{equation*}
With derivatives through order $2N$ the exponent $6$ can be replaced
by $2N$. A multiplier in a subset of the coordinates has a point
mass in the other kernel variables. Products of these multipliers
have kernel measure norms at most the product of the individual
bounds. We use this observation also for nonorthogonal dilations.

\subsection{The cone square function}
Here is the form of the three-dimensional square function estimate
that we shall use. For $0<d<1$ let $\Gamma_d$ be the $d$-neighbourhood
of the truncated cone
\[
 \Gamma=\{(\xi',\xi_3)\in\R^2\times\R:|\xi'|=\xi_3,\quad
                           1/2\le \xi_3\le1\}.
\]
Cover $\Gamma_d$ by finitely overlapping plates $\pi$ of dimensions
comparable to $1\times d^{1/2}\times d$, with long axis along a
generator and short axis normal to the cone.

\begin{theorem}[Guth, Wang and Zhang {\cite[Theorem~1.1, p.~551]{GWZ}}]\label{gwz}
Suppose $\supp\widehat G\subset\Gamma_d$ and $G=\sum_\pi G_\pi$ with
$\supp\widehat G_\pi\subset\pi$. For every $\epsilon>0$,
\[
 \|G\|_{L^4(\R^3)}
 \le C_\epsilon d^{-\epsilon}
     \left\|\left(\sum_\pi|G_\pi|^2\right)^{1/2}\right\|_{L^4(\R^3)} .
\]
\end{theorem}

We take the pieces from a smooth partition adapted to the plates.
The uniformity in the decomposition is stated in the footnote to
\cite[Theorem~1.1]{GWZ}. In coordinates along the three plate axes,
rescaled by their respective lengths, the cutoffs are supported in
a fixed box with uniform derivatives through order six. The preceding
kernel bound applies. Such a partition is obtained by dividing
adapted bumps by their sum on the cone neighbourhood. Intersecting
plates have axes differing by $O(\sqrt d)$ and the component of one
generator in the other normal direction is $O(d)$, so the coordinate
changes between intersecting rescaled plates have bounded norm.
A fixed compact radial interval away from zero may replace $[1/2,1]$
by a finite decomposition. We use the theorem on the two sheets
separately.

\subsection{Transverse hypersurfaces}
We use the multilinear restriction estimate of Bennett, Carbery
and Tao \cite{BCT} in dimension four for the circle and in dimensions
three and four for the other curves. We need polynomial dependence
on the reciprocal of the transversality parameter. Appendix~\ref{sec:appendix}
gives a proof of the version below.

\begin{prop}\label{bct}
Let $n=3$ or $4$ and put $q_n=2/(n-1)$. For $1\le j\le n$ let
$\Sigma_j$ parametrize a hypersurface in $\R^n$ on an
$(n-1)$-dimensional parameter cube of side at most one. Write
\[
 \cE_j u(X)=\int e^{iX\cdot\Sigma_j(z)}u(z)\dd z.
\]
Let $D\ge2$. Assume that each $\Sigma_j$ extends to an open set
containing the full $D^{-1}$-neighbourhood of $\supp u_j$ in
$\R^{n-1}$. Throughout this neighbourhood its derivatives of orders
$1$ through $512$ are continuous and bounded by $D$, and the least
singular value of $d\Sigma_j$ is at least $D^{-1}$. If the unit normals $N_j$ satisfy
\[
 |\det(N_1(z_1),\ldots,N_n(z_n))|\ge D^{-1}
 \quad (z_j\in\supp u_j),
\]
then, for every $\epsilon>0$ and every cube $Q$ of side $R\ge1$,
\begin{equation}\label{mult}
 \int_Q\prod_{j=1}^n|\cE_j u_j(X)|^{q_n}\dd X
 \le C_\epsilon D^{C_\epsilon} R^\epsilon
                    \prod_{j=1}^n\|u_j\|_2^{q_n}.
\end{equation}
\end{prop}
The order $512$ is a convenient uniform choice, as explained in
Appendix~\ref{sec:appendix}. A domain covered by $O(D^C)$ such
cubes costs only an additional fixed power of $D$, by partitioning
the densities and using $q_n\le1$. The exponent in \eqref{mult}
depends only on $\epsilon$ and $n$ for the stated derivative order.

We also use the discrete functional form of the Loomis--Whitney
inequality \cite{LW}. If $P_j$ deletes the $j$th coordinate and
$g_j\ge0$ on $\mathbb Z^{n-1}$, then
\begin{equation}\label{lw}
 \sum_{k\in\mathbb Z^n}\prod_{j=1}^n g_j(P_jk)^{1/(n-1)}
 \le\prod_{j=1}^n\left(\sum_{m\in\mathbb Z^{n-1}}g_j(m)\right)^{1/(n-1)}.
\end{equation}
In summing over each coordinate, take the factor independent of it
outside the sum and apply H\"older with exponent $n-1$ to each of
the remaining factors. This gives \eqref{lw}.

\subsection{A two-point integral}
The following estimate will allow us to treat functions supported on
sets of very small measure before decomposing in frequency.

\begin{lemma}\label{pair}
For $0<a<b<\infty$,
\[
 \int_a^b\int_{\HH}|A_r f(X)|^4\dd X\dd r
             \lesssim_{a,b}\|f\|_2^4 .
\]
\end{lemma}
\begin{proof}
For $B\ge0$ in $L^2(S^1)$ write $a_0=\int B^2\dd\sigma$ and
$m=\int zB(z)^2\dd\sigma(z)$. Unless $B=0$ we have $|m|<a_0$.
Cauchy--Schwarz with weight $1-z\cdot m/a_0$, whose reciprocal
has integral $(1-|m|^2/a_0^2)^{-1/2}$, gives
\[
 \left(\int B\dd\sigma\right)^4
 \le a_0^2-|m|^2
 =\iint (1-z\cdot z') B(z)^2 B(z')^2\dd\sigma(z)\dd\sigma(z').
\]
Set $Y_j=X(re^{i\theta_j},0)$ and write
$Y_1^{-1}Y_2=(d e^{i\alpha},v)$. With
$\eta=\theta_2-\theta_1\bmod 2\pi$ in $(0,2\pi)$ we have
\[
 d=2r\sin(\eta/2),\quad v=r^2\sin(\eta/2)\cos(\eta/2),\quad
 \alpha=\theta_1+\eta/2+\pi/2.
\]
Since $4v/d^2=\cot(\eta/2)$, these equations determine the original
variables off the diagonal. The absolute Jacobian from
$(X,r,\theta_1,\theta_2)$ to $(Y_1,Y_2)$ is $r^3(1-\cos\eta)$.
Apply the preceding inequality to $B(z)=|f(X(rz,0))|$ and change
variables. The angular factor cancels and $r^{-3}$ is bounded.
\end{proof}

\section{A local fourth moment}\label{sec:local}
Let $I=[1/4,1]$ and let $I'$ be a compact subinterval of $(0,\infty)$
containing $I$ in its interior. Choose $\rho\in C^\infty_c((0,\infty))$
equal to one near $[1,2]$. Set
\[
 F^0(X,q)=\rho(2\sqrt q) A_{2\sqrt q} f(X)\quad(q>0)
\]
and extend by zero. Decompose the $u$ and $q$ frequencies by smooth
inhomogeneous dyadic partitions. Denote the two scales by $K,H\ge1$,
respectively, and put $L=\max(K,H)$. At scale one we allow a low pass
cutoff. At every other scale we split into the two signs. All cutoffs
come from a fixed finite collection by dilation.

For a symbol $a$ on the angular variables define $T[a]$ by
\begin{equation}\label{chirp}
\begin{split}
 \widehat{T[a]f}_{u,q}(x,\lambda,\tau)
 &=\frac{\chi(\lambda/K)\psi(\tau/H)}{4\pi}
   \int_{\C} e^{i\lambda\om(x,y)-i\tau|x-y|^2/4}
       \rho(|x-y|)a(\theta,\phi)\widehat f_u(y,\lambda)\dd y,\\
 \theta&=\arg(y-x),\qquad \phi=\arg(\tau+i\lambda),\qquad
 \gamma=\theta+2\phi.
\end{split}
\end{equation}
Here $\chi,\psi$ denote the cutoffs just specified. Since
$dy=2\dd q\dd\theta$ in the polar substitution $y=x+2\sqrt q\,e^{i\theta}$,
the corresponding projection of $F^0$ is $F=T[1]f$. We use
$Z=(X,q)$ for a space-time point.

\begin{prop}\label{local}
Let $\Omega$ be a fixed bounded box in $\HH$. There are $C,c>0$
such that, for every measurable $E$ of measure at most one and
$|f|\le\ind_E$,
\begin{equation}\label{goal}
 \int_{\Omega\times I'}|F(Z)|^4\dd Z\le C L^{-1-c}|E|.
\end{equation}
The constants are independent of the location of $E$.
\end{prop}

We prove Proposition~\ref{local} in Sections~\ref{sec:local}--\ref{sec:endpoint}.
Only the bound $\|f\|_1\le1$ will enter the estimates of rapidly
decreasing errors. The uniformity in the position of $E$ is useful
when summing over translates in Section~\ref{sec:global}.

\subsection{The sequence of frequencies}
For $L\ge2$ one has
\begin{equation}\label{basic}
 \|F\|_\infty\lesssim\|f\|_\infty,\qquad
 \|F\|_2^2\lesssim H L^{-2}\|f\|_2^2,\qquad
 \|F\|_4^4\lesssim\|f\|_2^4.
\end{equation}
The first and third estimates follow from the uniform $L^1$ bounds
for the two projection kernels and Lemma~\ref{pair}. For the second,
fix $\lambda,\tau$ and remove the pure quadratic phases in $x,y$.
The mixed phase is $x\cdot((\tau+i\lambda)y)/2$. Since
$|\tau+i\lambda|\sim L$, Plancherel gives an operator norm $O(L^{-1})$
on $L^2(\R^2)$. Inserting $\rho(|x-y|)$ costs a constant by Fourier
inversion of this smooth compactly supported function of $x-y$.
Integrate in $\tau$ and use Plancherel in $\lambda$.

Suppose \eqref{goal} fails. For $|E|<L^{-2}$ the last bound in
\eqref{basic} already gives \eqref{goal} with $c=1$. We use
$A\ls B$ to mean that $A\le C_\varepsilon L^\varepsilon B$ for
every $\varepsilon>0$ along the sequence chosen below, and $A\gs B$
to mean $B\ls A$. All $L^{o(1)}$ factors through the proof of
Proposition~\ref{local} refer to this one sequence or a specified
subsequence. The factors may differ, but are uniform in the cubes
and angular indices. Fixed powers and finite products preserve this
convention. A quantity written $L^{-o(1)}$ as a lower bound is
bounded below by $c_\varepsilon L^{-\varepsilon}$ for each
$\varepsilon>0$. There is a sequence $L\to\infty$ for which
\begin{equation}\label{bad}
 L^{-2}\le |E|\le1,\qquad
 L\int_{\Omega\times I'}|F|^4\dd Z\gs |E|.
\end{equation}
Indeed, apply failure successively with $c=1/n$ and constants tending
to infinity. The first two bounds of \eqref{basic} imply $L/H\ls1$.
If $K/L\le L^{-\eta_0}$ along a subsequence for some $\eta_0>0$,
we shall obtain a contradiction in Section~\ref{sec:smallK}.
In all other cases
\begin{equation}\label{comparable}
 M=\frac{L}{\min(K,H)}\ls1 .
\end{equation}
In this regime the signs of both frequencies are fixed within a
piece. We may thus work in a single quadrant for $\phi$.

\subsection{Two estimates for angular cutoffs}
An interval in $\gamma$ of length comparable to $b$ will be called
a window of width $b$. We allow the full circle at $b=1$. Its cutoff
may include a product of a fixed number of cutoffs at larger widths.
The width of the smallest factor controls derivatives of the product.

\begin{lemma}\label{arc}
Assume \eqref{comparable}. Let $a$ be the product of a window cutoff
of width $b$, a bounded function of $\theta$ supported on an arc $J$,
and, optionally, a smooth cutoff in $\phi$ at scale at least $b$. Then
\begin{equation}\label{arcineq}
 \|T[a]\|_{\infty\to\infty}\lesssim M^C|J|,
\end{equation}
where the function of $\theta$ is bounded by one.
\end{lemma}
\begin{proof}
Fix $\theta$. In the $(\tau,\lambda)/L$ plane the symbol is supported
in a bounded number of rectangles of length $O(1)$ and width $O(b)$
with long side radial. In coordinates rescaling the short side to
unit size the positive-order derivatives of $\phi$ are $O_k(b)$
on this support. This follows by writing the angle relative to the
long axis as $\arctan(bv/t)$ with $|t|\sim1$. Thus a fixed number
of derivatives of the rescaled symbol are bounded by $CM^C$.
More precisely the two scalar band cutoffs cost at most $C_k M^k$
at order $k$, and the angular derivatives at scale $b$ are compensated
by the factor $b$ above. On each rescaled rectangle derivatives
through order six thus suffice for the kernel bound in
Section~\ref{sec:pre}, with $B=CM^C$. Inverting \eqref{chirp}
translates the kernel to the arguments
\[
     u+\om(x,y)-v,\qquad q-|x-y|^2/4 .
\]
Integrate its absolute value first in $v$ and then in $|x-y|^2/4$.
The remaining integration in $\theta$ costs $|J|$.
\end{proof}

\begin{lemma}\label{square}
Let $L^{-0.46}\le d\le1$. Suppose that a family of at most $L^3$
symbols $a_i$ satisfies $|\partial_\theta^k a_i|\le C_k d^{-k}$
and that their supports have bounded overlap after enlargement by
$C_\rho d$ in $\theta$ at each fixed $\phi$. Here $C_\rho$ is a
sufficiently large constant depending on $\supp\rho$. Then
\begin{equation}\label{squareineq}
 \sum_i\|T[a_i]f\|_2^2\lesssim H L^{-2}\|f\|_2^2.
\end{equation}
\end{lemma}
\begin{proof}
Fix the two frequencies and remove the two pure phases as before.
Write $B y=(\tau+i\lambda)y/2$. Split the $y$ plane into squares
$Q$ of side $d$ with centres $y_Q$. For the contribution of each
$Q$ we may restrict the horizontal Fourier variable to the disc
$|\zeta-B y_Q|\le C Ld$. To see this, the kernel in $(\zeta,y)$
outside that disc is bounded, for each $N$, by
\[
 C_N(1+d|\zeta-B y|)^{-N}\ind_{\{|\zeta-B y|\gtrsim Ld\}}.
\]
This follows by integration by parts in $x$, using the support
of $\rho$. Each $y$ belongs to one square, so the same estimate
bounds the kernel obtained by summing the tails. Its two Schur
integrals are at most $C_N d^{-2}(1+Ld^2)^{2-N}$. Since
$Ld^2\ge L^{0.08}$, the errors are negligible even after summing in $i$.

For a fixed square expand the amplitude in a Fourier series in
$(y-y_Q)/d$ after inserting a cutoff on a slightly larger square.
The coefficients satisfy
\[
 \sum_i|c_{i,k}(x)|^2\lesssim_N(1+|k|)^{-N},\qquad k\in\mathbb Z^2.
\]
Indeed, the derivative bounds give rapid decay and the overlap
hypothesis bounds the number of possible indices at each $x$.
For fixed $k$ the remaining operator is a scaled Fourier transform
of the same modulated function for every $i$. Plancherel gives a
factor $CL^{-2}$ in the squared norm. Sum over $k$ and then over
$Q$, using the bounded overlap of the frequency discs.
More precisely the triangle inequality in $\ell^2_i(L^2_x)$
for the sum in $k$ costs $\sum_k C_N(1+|k|)^{-N/2}<\infty$
for $N>4$. Squaring and summing the contributions of the discs
therefore gives the fixed-frequency bound
\[
 \sum_i\|S_{\lambda,\tau,i}g\|_{L^2_x}^2
     \lesssim L^{-2}\sum_Q\|\ind_Q g\|_{L^2_y}^2
     =L^{-2}\|g\|_{L^2_y}^2 ,
\]
where $S_{\lambda,\tau,i}$ is the horizontal integral in
\eqref{chirp} with symbol $a_i$. Taking $g=\widehat f_u(\cdot,\lambda)$,
integrating in $\tau$ over length $O(H)$ and applying Plancherel
in $\lambda$ proves \eqref{squareineq}.
\end{proof}

\section{Rescaling near a plane}\label{sec:rescale}
Set
\[
 h=L^{-9/20},\qquad R=L^{1/100}.
\]
Fix a window $|\gamma-\gamma_0|\le Cb$ with $h\le b\le1$.
Except for the initial full circle we take $Cb<1/10$.
Let $Z_0=(x_0,u_0,q_0)$ be a reference point in a fixed neighbourhood
of $\Omega\times I'$ with $r_0=2\sqrt{q_0}\sim1$. We use the real
linear coordinates in the frequency variables $\Xi=(\zeta,\lambda,\tau)$
given by
\begin{equation}\label{boost}
\begin{aligned}
 z&=\frac{2\zeta-i\lambda x_0}{r_0L},&
 w&=\frac{\tau+i\lambda}{L},\\
 U&=\tfrac12(e^{-i\gamma_0}z+\bar w),&
 V&=\tfrac1{2b}(e^{-i\gamma_0}z-\bar w),\\
 z'&=U+V,& w'&=\overline{U-V}.
\end{aligned}
\end{equation}
For the full circle take $(z',w')=(z,w)$.
Write $(z',w')=\mathsf B\Xi/L$ and introduce the dual coordinates
\begin{equation}\label{space}
 s=L\mathsf B^{-\trans}(Z-Z_0).
\end{equation}
We have $\|\mathsf B\|\lesssim b^{-1}$ and
$\|\mathsf B^{-1}\|\lesssim1$.

For a proper window, the identity $z=e^{i\theta}w$ on the cone
gives $V=itU$ with $t=b^{-1}\tan((\gamma-\gamma_0)/2)$. In particular,
\begin{equation}\label{angles}
\begin{split}
 |z'|=|w'|&\sim1,\\
 \theta'=\arg z'-\arg w'&=\theta-\gamma_0,\\
 \gamma'=\arg z'+\arg w'&=2\arctan\big(b^{-1}\tan((\gamma-\gamma_0)/2)\big).
\end{split}
\end{equation}
Indeed $U$ is, up to sign,
$|w|e^{i(\theta-\gamma_0)/2}\cos((\gamma-\gamma_0)/2)$.
Thus the derivative of $\gamma'$ with respect to $\gamma$ is
comparable to $b^{-1}$ throughout the window. At the initial scale
$\theta'=\theta$ and $\gamma'=\gamma$.

Cover the region of integration by cubes of side $R/(Lb)$ in $Z$,
using the centre of each as $Z_0$. In its $s$ coordinates take the
cubes of a grid of side $R$ that meet it. Their inverse images have
diameter $O(R/(Lb))$. Fixed dilates have bounded overlap, first
within each grid and then across the original cubes. We may further
subdivide the $R$-cubes into cubes of side $T\le R$, retaining boundary
cubes in full. The coarse reference point is unchanged.

\subsection{Fourier localization}
The \emph{model set} for $a$ is the image under \eqref{boost} of
\[
 (z,w)=(e^{i\theta}w,w),\qquad w=(\tau+i\lambda)/L,
\]
with the frequencies and angles in the support of the cutoffs in
\eqref{chirp}, including $a$. For a cube in the $s$ coordinates let
$W$ denote a smooth cutoff equal to one on the cube and supported
in a fixed dilate, with derivatives at the scale of the cube.

\begin{lemma}\label{localize}
Assume \eqref{comparable}. Suppose $a$ is supported in the given
window and its angular derivatives of order $k$ are bounded by
$C_k L^{0.46k}$. Let $T$ be a fixed positive power of $L$ with
$T\le R$. Outside the $CT^{-1+1/100}$-neighbourhood of the model
set, the Fourier transform in $s$ of $W T[a]f$ has $L^1$ and $L^2$
norms $\negl$ for every $J$. The same holds after multiplication by
any fixed power of the frequency norm. Here $W$ is adapted to
a $T$-cube in the grid above, including $T=R$.
\end{lemma}
\begin{proof}
Write $\mathcal D$ for the model set, $\xi$ for the frequency dual
to $s$, and $Y=(y,v)$. The kernel from $f(Y)$ to the Fourier
transform in the lemma is, up to a fixed constant,
\[
 \mathcal K(\xi,Y)=L^2\iiint e^{i\Phi-i s\cdot\xi} W(s)
   \rho(|x-y|)a(\theta,\phi)
   \chi(L\beta/K)\psi(L\alpha/H)\dd s\dd\alpha\dd\beta ,
\]
where $(\tau,\lambda)=L(\alpha,\beta)$, $Z=Z_0+L^{-1}\mathsf B^\trans s$,
and
\[
 \Phi=L\big[\alpha(q-|x-y|^2/4)+\beta(u+\om(x,y)-v)\big].
\]
For $d_1=\dist(\xi,\mathcal D)\ge CT^{-1+1/100}$ we claim
\begin{equation}\label{loc:kernel}
 \sup_Y |\partial_\xi^\nu\mathcal K(\xi,Y)|
       \le C_{\nu,m,J} L^{-J}(1+|\xi|)^{-m}
\end{equation}
for any fixed $\nu,m,J$. The constants may depend on the exponent
$\log T/\log L$. Derivatives in $\xi$ insert powers of $s$ of
polynomial size, since $|s|\lesssim R/b$ throughout these grids.

Put $D_0=L^{-1/2}$. If $||x_0-y|^2/4-q_0|>C D_0$, then
$|\partial_\alpha\Phi|\gtrsim LD_0$ on the support, since
$|Z-Z_0|\lesssim R/(Lb)\lesssim L^{-0.54}$ and $|y|$ is bounded.
First integrate by parts $m$ times in $s$ for $|\xi|\ge1$, treating
$e^{i\Phi}$ as part of the amplitude. This costs at most a fixed
power $L^{C_{\nu,m}}$. Then integrate $N$ times in $\alpha$ using
the affine phase. A derivative on the angular and band cutoffs
costs at most $C L^{0.46}$ for large $L$, since $L/H\ls1$.
The factors produced by differentiating $\Phi$ in $s$ are affine
in $(\alpha,\beta)$, with no dependence on $v$. The bound is
\[
 C_{\nu,m,N} L^{C_{\nu,m}}(1+|\xi|)^{-m}
               (L^{0.46}/(LD_0))^N .
\]
For $|\xi|<1$ omit the first integration. This proves
\eqref{loc:kernel} in the first region.

Otherwise the gradient in $Z$ is
$\big(\tau(y-x)/2+i\lambda y/2,\lambda,\tau\big)$.
Replacing $x$ by $x_0$ in the frozen linear term and $|y-x|$
by $r_0$ costs $O(D_0/b)=O(L^{-0.05})$ after applying
$\mathsf B/L$. Thus $|\nabla_s\Phi-\xi|\ge d_1/2$.
Set $s=s_B+Tz$ about the centre $s_B$ of the cube. The rescaled
phase has second derivatives $O(T^2/(Lb^2))=O(L^{-0.08})$
and higher derivatives zero. Amplitude derivatives are bounded
uniformly since $T L^{0.46}/(Lb)\lesssim L^{-0.08}$, apart from
the fixed polynomial cost of $s^\nu$. The gradient of the
rescaled difference phase is at least $Td_1/2$. Integrating by
parts with the gradient divided by $i$ times its squared length
gives
\[
 |\partial_\xi^\nu\mathcal K(\xi,Y)|
    \lesssim_{\nu,N} L^{2+C_\nu} T^4(1+Td_1)^{-N}.
\]
Indeed, derivatives of that vector field of each fixed order are
$O_N((Td_1)^{-1})$. Since $Td_1\gtrsim T^{1/100}$ and
$d_1\gtrsim|\xi|$ at large frequencies, this proves
\eqref{loc:kernel}. Integrating against $|f|$ costs at most one.
Taking $m$ larger than the desired weight plus five proves both
Fourier norm bounds.
\end{proof}

For later use let $\varrho$ be one on this neighbourhood and
supported in its double, with derivatives of order $k$ bounded by
$C_k T^k$. One may convolve the indicator of an intermediate
neighbourhood with a smooth probability density at a small fraction
of its width. Write $H_0=WT[a]f$. By \eqref{loc:kernel},
$(1-\varrho)\widehat H_0$ and any fixed number of its derivatives
are negligible in weighted $L^1$ and $L^2$. The inverse transform
is negligible also in $L^\infty$ and $L^1$, the latter by integrating
by parts six times. The conclusions persist after any of the smooth
multipliers below, whose derivatives of each fixed order grow at
most polynomially in $L$. For a bounded measurable frequency
restriction we use only the Fourier norm bounds and their
$L^\infty$ and $L^2$ consequences.

In what follows a negligible term is bounded by $\negl$ for every
$J$. There are only polynomially many cubes and indices. By
\eqref{bad} all such errors remain negligible after summation.

\begin{cor}\label{mass}
For a product of cutoffs as in Lemmas~\ref{arc} and \ref{localize},
with $W$ adapted to an $R$-cube, we have
\begin{equation}\label{energy}
 \int |W T[a]f|^2\dd s\ls R^{4-1/4}.
\end{equation}
\end{cor}
\begin{proof}
Partition $\theta'$ into arcs of length $R^{-1/4}$. By
\eqref{angles} and Lemma~\ref{arc}, each piece is bounded by
$L^{o(1)}R^{-1/4}$ in absolute value. The thickened model sets
have bounded overlap since $|z'|,|w'|$ are bounded below and
$R^{-1+1/100}\ll R^{-1/4}$. Plancherel and Lemma~\ref{localize}
give an upper bound $L^{o(1)}R^{1/4}R^4R^{-1/2}$.
\end{proof}

\subsection{A hyperplane section}
Let $\delta$ be a fixed negative power of $L$ and set
$T=\delta^{-10}\le R$. Let $G=WT[a]f$ on a $T$-cube, where $a$
is the window cutoff. Write $\ell=(\ell_z,\ell_w)$ for a unit vector
in $\R^2\times\R^2$. Let $P$ be a smooth Fourier multiplier cutting
off to a fixed annulus and to the slab
$|\ell\cdot(z',w')|\le C\delta$. We use a product of a fixed annular
cutoff and a one-dimensional cutoff at scale $\delta$.

\begin{lemma}\label{section}
Assume \eqref{comparable}. If $\big||\ell_z|-|\ell_w|\big|\ge c\delta^{1/50}$, then
\begin{equation}\label{slab}
 \|PG\|_4^4\le L^{o(1)}\delta^{1/4}\|G\|_2^2+\negl .
\end{equation}
All norms here are in the $s$ coordinates.
\end{lemma}
\begin{proof}
Set $d_T=CT^{-1+1/100}$, so $d_T\lesssim\delta^{9.9}$.
Use the auxiliary cutoff $\varrho$ from the proof of
Lemma~\ref{localize} and write $G^0=\mathcal F^{-1}(\varrho\widehat G)$.
The difference $P(G-G^0)$ is negligible in $L^\infty$ and $L^2$,
hence in $L^4$. We will estimate $PG^0$. We need no uniform
$L^1$ kernel bound for $\varrho$.

Rotate the two frequency planes separately so that the components
of $\ell$ point along their first axes and have lengths $a_1,b_1$.
Put $u_1=a_1 z'_1+b_1 w'_1$ and $v_1=-b_1 z'_1+a_1 w'_1$.
On the support of $\widehat{PG^0}$ the quadratic form
$|z'|^2-|w'|^2$ is $O(d_T)$ and $|u_1|\lesssim\delta$. Substitution
of $z'_1=a_1u_1-b_1v_1$, $w'_1=b_1u_1+a_1v_1$ gives
\[
 |(b_1^2-a_1^2)v_1^2+(z'_2)^2-(w'_2)^2|\lesssim\delta .
\]
Put $\mu=|b_1^2-a_1^2|^{1/2}\gtrsim\delta^{1/100}$,
$v_2=\mu v_1$. Permuting the last three coordinates and changing
the sign of the quadratic form if necessary gives coordinates
$\xi^\flat=(\xi',\xi_3)$ with
$\big||\xi'|^2-\xi_3^2\big|\lesssim\delta$.
Since the original norm is comparable to one and $|u_1|\lesssim\delta$,
$c\delta^{1/100}\le|\xi^\flat|\le C$.
Split smoothly into dyadic annuli $|\xi^\flat|\sim A$ and into
the two signs of $\xi_3$. On such an annulus
\[
 \big||\xi'|-|\xi_3|\big|\lesssim\delta/A,\qquad
 |\xi_3|\sim A .
\]
By using finitely many overlapping radial intervals per annulus
and a further constant dilation we may work with the truncation
of Theorem~\ref{gwz}. Denote a resulting piece by $G_A$, suppressing
the sheet and interval indices.

Use frequency coordinates $(u_1,\xi^\flat/A)$ and the inverse
transpose coordinates $(t,x')$ in physical space. In these
coordinates the partial Fourier transform of the transformed
function $H_A$ at $t$ is
\[
 \mathcal F_{x'}H_A(t,\xi)
   =(2\pi)^{-1}\int e^{it u_1}\widehat H_A(u_1,\xi)\dd u_1.
\]
Thus its support lies in a fixed $C\delta/A^2$-neighbourhood of
the truncated cone for every $t$. Take a single smooth plate
partition there, independent of $t$, and pull its multipliers
back as $P_{A,j}$. Theorem~\ref{gwz} with exponent $\epsilon/4$,
followed by integration in $t$, gives
\[
 \|G_A\|_4^4\lesssim_\epsilon \delta^{-\epsilon}
       \int\left(\sum_j |P_{A,j}G_A|^2\right)^2\dd s .
\]
The physical Jacobian multiplies both integrals by the same
constant. The angular mesh is comparable to $\sqrt\delta/A$,
so there are $O(A/\sqrt\delta)$ plates.

A plate extends along a generator. In $\xi^\flat$ its transverse
widths are $O(\sqrt\delta)$ and $O(\delta/A)$. Together with
$|u_1|\lesssim\delta$, undoing the stretch by $\mu$ puts it within
$C\delta^{1/2-1/100}$ of a line in the original coordinates.
On the model set $|z'|,|w'|\gtrsim1$, so $\arg z'-\arg w'$ is
Lipschitz locally with uniform constant. The two rays of the line
therefore determine at most two arcs in $\theta$ of length
$O(\delta^{1/2-1/100})$, by \eqref{angles}. Allow a further
$3d_T$ enlargement before choosing the arcs. Choose smooth cutoffs
equal to one on these arcs, supported on arcs of twice their
length. These satisfy the derivative bounds of Lemma~\ref{localize}.
After inserting the cutoffs in \eqref{chirp}, the complementary
model set misses the multiplier support by at least $d_T$. Its
contribution is negligible by \eqref{loc:kernel}. We can also
replace $G^0$ by $G$ in this multiplier by the tail estimate.

The annular cutoff is fixed, the slab is a dilate of a fixed
one-dimensional symbol, and the radial and sheet cutoffs in the
three new coordinates are fixed smooth functions of $\xi^\flat/A$.
The plate symbols have the rescaled bounds in Section~\ref{sec:pre}.
The kernel measure of their product has uniformly bounded variation,
independent of $A,\mu$ and $\ell$. Lemma~\ref{arc} now yields
\[
 \|P_{A,j}G_A\|_\infty\ls\delta^{1/2-1/100}.
\]
Use this in one square sum and integrate the other by Plancherel.
Bounded plate overlap gives
$\|G_A\|_4^4\ls\delta^{1/2-2/100-\epsilon}\|G_A\|_2^2+\negl$.
There are $O(1+|\log\delta|)$ pieces and their squared norms sum
to at most $C\|G\|_2^2$. H\"older in the sum of the fourth roots
costs at most $C(1+|\log\delta|)^3$ in the fourth power.
With $\epsilon=1/8$ the exponent before this loss is $0.355>1/4$.
This proves \eqref{slab}. The slab itself remains in the estimate.
It can be dropped on a summand only when its symbol equals one
on the thickened model set of that summand.
\end{proof}

\subsection{Small central frequencies}\label{sec:smallK}
Suppose $K/L\le L^{-\eta_0}$ on a subsequence. Then $H=L$.
Use the initial coordinates and
$\delta=L^{-\min(\eta_0/2,1/2000)}$. Lemma~\ref{localize} still
applies to the full window and to pure $\theta$ cutoffs. Its proof
uses frequency derivatives only in $\tau/L$. The bound for short
arcs now follows directly from the two scalar projection kernels
with no factor of $M$. More explicitly, in \eqref{loc:kernel}
only $\alpha$ is differentiated in frequency, so the small width
$K/L$ of the $\beta$ band never occurs in a denominator. In the
plate estimate a pure $\theta$ cutoff restricts the original
average before the two scalar projections. Its bound is therefore
the length of its support times a fixed constant. These are the
only two uses of \eqref{comparable} in Lemma~\ref{section}.
On each $T$-cube the localized support, apart from the tail, satisfies
\[
 |\operatorname{Im} w|\lesssim K/L+T^{-1+1/100}=o(\delta).
\]
Choose $P$ equal to one there, with normal in the $w$ plane. Then
$WF=P(WF)+O_J(L^{-J})$ in $L^4$ by \eqref{loc:kernel}.
Returning to $Z$ coordinates and using bounded overlap and
\eqref{basic}, we get
$\int_{\Omega\times I'}|F|^4\ls\delta^{1/4}L^{-1}|E|$,
contrary to \eqref{bad}. Henceforth \eqref{comparable} holds.

\section{Iteration in the second angular variable}\label{sec:iterate}
First fix the exponent $C_{\rm ml}$ of $D$ in \eqref{mult} for
$n=4$ and $\epsilon=1/100$, increasing it to at least one. Set
$C_{\rm tr}=800+4C_{\rm ml}$. Fix an integer
\[
 N_0>\max\{10^5,432000\,C_{\rm tr}\}.
\]
We take $L$ sufficiently large after this choice. Put
\begin{equation}\label{scales}
 g=h^{1/N_0},\qquad \delta=g^{100},\qquad
 T=\delta^{-10},\qquad u_*=\delta^{30}.
\end{equation}
The widths at successive generations are $1,g,\ldots,g^{N_0}=h$.
The following table records the scales for the circle. Here
$b=g^j$ with $0\le j<N_0$.
\begin{center}
\setlength{\tabcolsep}{5pt}
\begin{tabular}{@{}lll@{}}
\hline
Scale & Definition & Estimate used below\\
\hline
$h$ & $L^{-9/20}$ & $Lh^2=L^{1/10}$,\quad $L^3h^7=L^{-3/20}$\\
$R$ & $L^{1/100}$ & $R/(Lb)\le L^{-0.54}$\\
$g$ & $h^{1/N_0}$ & $g^{N_0}=h$,\quad $g^{1/2}=o(1)$\\
$\delta$ & $g^{100}$ & $b\delta^8\ge L^{-0.46}$,\quad
 $\delta^{-C_{\rm tr}}\le R^{1/96}$\\
$T$ & $\delta^{-10}$ & $T=o(R)$,\quad $T^{-1+1/100}=o(\delta^8)$\\
$u_*$ & $\delta^{30}$ & $\delta^{-16}u_*=\delta^{14}=o(g)$\\
\hline
\end{tabular}
\end{center}
Indeed $\delta=L^{-45/N_0}$, so $45C_{\rm tr}/N_0<1/9600$,
$450/N_0<1/100$ and $9/20+360/N_0<0.46$.
Constants in the partitions and in the estimates for a fixed
generation may depend on $N_0$. The exponents of $\delta^{-1}$
in the transverse estimate do not. We choose the number of
integrations by parts for \eqref{loc:kernel} only after fixing
$N_0$ and the desired power of decay.
Each parent cutoff of width $b$ is multiplied by a smooth partition
in $\gamma$ of mesh $bg$. We use a common grid at each generation,
rounding each mesh to a comparable integral subdivision of the
circle. Only nonzero products are retained. The number of products
meeting an interval of length equal to the current mesh is bounded
by $C^{N_0}$, since every ancestor must meet that interval.

\begin{prop}\label{narrow}
Under \eqref{bad} and \eqref{comparable}, the pieces $F_a=T[a]f$
at width $h$ satisfy
\begin{equation}\label{last}
 \sum_a\int_{\Omega\times I'}|F_a|^4\dd Z\gs L^{-1}|E|,
 \qquad
 \sum_a\|F_a\|_2^2\lesssim L^{-1}|E|.
\end{equation}
\end{prop}

Fix a parent. Subdivide each child further by partitions of mesh
$b\delta^8$ in $\gamma$ and $\delta^8$ in $\theta$. Write $F_i$
for the resulting pieces. There are $O(\delta^{-16})$ per parent.
The normalized model directions $(z',w')/|w'|$ for piece $i$ lie
within $C\delta^8$ of a single $n_i\in S^1\times S^1$ by
\eqref{angles}. The choice of quadrant for $\phi$ separates the two
possible lifts of $(\theta,\gamma)$. We require
\[
 T\le R/100,\qquad R^{-1+1/100}\ll\delta^8,\qquad
 b\delta^8\ge L^{-0.46}.
\]
These inequalities follow from the table. Fixing $\phi$ translates
the $\theta$ grid to the $\gamma$ grid. An interval of length
$2C_\rho L^{-0.46}$ then meets $O(1)$ cutoffs of each mesh, including
the two fine meshes. There are at most $C^{N_0+2}$ products at
each enlarged point and $O(C^{N_0}h^{-1}\delta^{-16})\le L^3$
in all. The product rule gives the derivative bounds in
Lemma~\ref{square} with $d=L^{-0.46}$. Thus, writing $\mathcal A_j$
for the indexed family of parents and $\mathcal I(a)$ for their
fine pieces, we have
\begin{equation}\label{generation:energy}
 \sum_{a\in\mathcal A_j}\left(\|F_a\|_2^2+
            \sum_{i\in\mathcal I(a)}\|F_i\|_2^2\right)
       \lesssim_{N_0}L^{-1}|E|.
\end{equation}
The first sum also holds at $j=N_0$. In particular we pay no
factor for the number of parents.

\subsection{Four transverse pieces}
On an $R$-cube $B$ take $W$ equal to one on $3B$ and set
$e_i=\|WF_i\|_{L^2_s}^2$. If
$|\det(n_{i_1},\ldots,n_{i_4})|\ge\delta^4$, then for all
$|v_j|\le20T$ we claim
\begin{equation}\label{four}
 \int_B\prod_{j=1}^4 |F_{i_j}(s+v_j)|^{2/3}\dd s
 \lesssim \delta^{-C}R^{-4/3+1/16}\prod_{j=1}^4 e_{i_j}^{1/3}
            +\negl .
\end{equation}
We give the details of the passage from surface measure to a thickened
surface, as the power of $R$ matters here.

Replace each translated factor by the corresponding translate of
$WF_i$ and discard the negligible tails in Lemma~\ref{localize}.
At the directions in question the cone is a smooth graph
$(\xi',p_i(\xi'))$ in suitable orthonormal coordinates, possibly
different for each factor. One can choose the vertical axis parallel
to the normal at $n_i$. The normals are proportional to $(z',-w')$.
Their determinant is bounded below by $c\delta^4$, since the angular
error is $O(\delta^8+R^{-1+1/100})$. The graph and a fixed extension
of its parameter domain stay away from the vertex. The graph points
arising from vertical projection have the same transversality bound.

The vertical error is $O(R^{-1+1/100})$. Divide it into
$O(R^{1/100})$ intervals of length $1/R$. In one interval write
the frequency as
\[
 \Sigma_i(\xi')+(k/R+a)\mathbf e_i,\qquad |a|\le1/R,
\]
where $\mathbf e_i$ is the vertical unit vector. A translation only
modulates the Fourier data. Use the centre of $B$ as origin and
expand $\exp(ia s\cdot\mathbf e_i)$ in a power series. After taking
out $(is\cdot\mathbf e_i/R)^m/m!$ and the modulation for $k/R$,
the density on the graph is the integral of the Fourier data against
$(Ra)^m\dd a$. Its $L^2$ norm is at most $CR^{-1/2}$ times the
$L^2$ norm of the data on the interval, by Cauchy--Schwarz.

Apply \eqref{mult} with $\epsilon=1/100$ and $D=C\delta^{-4}$.
Use subadditivity of the $2/3$ power before summing. The factorials
make the power series summable. For each factor the sum over $k$
costs at most $(C R^{1/100})^{2/3}$, since for $m_0$ disjoint
intervals the sum of the $2/3$ powers of their $L^2$ norms is bounded
by $m_0^{2/3}$ times the $2/3$ power of the total $L^2$ norm.
The four thickness factors give $R^{-4/3}$ and the additional
exponent is at most $1/100+8/300<1/16$. This proves \eqref{four}.

\subsection{Counting cubes with transverse directions}
On a $T$-cube $Q$ call an index active if
$\sup_{2Q}|F_i|>u_*$. Call $Q$ transverse if four active indices
satisfy the determinant condition in \eqref{four}. The four maxima
may occur at different points. To handle this, Lemmas~\ref{arc}
and \ref{localize} and Bernstein's inequality in the $s$ coordinates
give $\|\nabla_s(WF_i)\|_\infty\ls1$. Indeed the localized frequencies
lie in a fixed ball and the differentiated tail is negligible.
For every active index there is a ball in $3Q$ of radius at least
$L^{-o(1)}u_*$ on which $|F_i|>u_*/2$.

For each $s\in Q$ choose $v_1,\ldots,v_4$ independently and uniformly
in the ball of radius $20T$. For a fixed active quadruple the expected
integrand in \eqref{four} is at least
$L^{-o(1)}(u_*/T)^{16}u_*^{8/3}$. Integrate over the union of the cubes
for that quadruple, and then sum over quadruples. By \eqref{energy},
the volume of the transverse part of $B$ is bounded by
\begin{align}
 &L^{o(1)}\delta^{-C} R^{-4/3+1/16}
        (\max_i e_i)^{1/3}\sum_i e_i+\negl \notag\\
 &\hspace{25mm}\le L^{o(1)}\delta^{-C}R^{-1/48}\sum_i e_i+\negl .
 \label{volume}
\end{align}
Here $-4/3+1/16+(4-1/4)/3=-1/48$. In the inverse probability
bound $(T/u_*)^{16}u_*^{-8/3}=\delta^{-720}$. There are at most
$C_{N_0}\delta^{-64}$ quadruples, and \eqref{mult} costs at most
$C\delta^{-4C_{\rm ml}}$. Thus $C_{\rm tr}$ suffices for $C$ in
\eqref{volume}. For a boundary cube we integrate over $Q\cap B$,
keeping the whole of $3Q$ to find the four balls. Since $20T=o(R)$
all translated factors agree there with their localized versions.

For each parent and reference cube the volume factor in
\eqref{space} is $\mathfrak j=L^{-4}|\det\mathsf B|$. For any
piece $i$ of that parent,
$\mathfrak j e_i=\int |W(s(Z))F_i(Z)|^2\dd Z$.
For fixed parent, the supports of the enlarged $R$-cubes have
bounded overlap in each grid. They stay within a constant multiple
of the original cube of side $R/(Lb)$, so the overlap is bounded
also across grids. The same assertion holds for the enlarged
$T$-cubes, by first summing within each $R$-cube. Consequently
\eqref{volume} and \eqref{generation:energy} give a total transverse
volume, with parents counted separately, of at most
\[
 L^{o(1)}\delta^{-C_{\rm tr}}R^{-1/48}
 \sum_{a\in\mathcal A_j}\sum_{i\in\mathcal I(a)}\|F_i\|_2^2+\negl
 \ \ls\ R^{-1/96}L^{-1}|E|.
\]

\subsection{The remaining cubes}
On a nontransverse cube the active directions lie within $C\delta$
of a common hyperplane through the origin. Indeed, successively choose
a vector farthest from the span of those already chosen. Four distances
greater than $\delta$ would contradict the determinant bound.
Fix one such hyperplane for the whole cube, completing the span
arbitrarily if its dimension is less than three. For the empty
active set take a coordinate hyperplane. Write $\ell$ for the
chosen unit normal. The normalized directions and the entire model
sets differ only by bounded radial factors and $O(\delta^8)$
angular errors. Thus the slab of width $C\delta$ can contain
their $CT^{-1+1/100}$-neighbourhoods, with a fixed margin.

If $\big||\ell_z|-|\ell_w|\big|\ge c\delta^{1/50}$, take $P$ as
in Lemma~\ref{section}, equal to one on the thickened model sets of
the active pieces. Now $W$ is one on $Q$ and supported in $2Q$.
The sum of the inactive pieces is bounded there by
$C\delta^{-16}u_*=C\delta^{14}$. Since $P$ has bounded kernel norm,
on $Q$ the parent $F_{\rm par}$ differs from $P(WF_{\rm par})$
by at most $C\delta^{14}$ and a negligible error. On the set
$|F_{\rm par}|>g$ we may absorb this difference. Summing \eqref{slab}
over these cubes and the parents by bounded overlap and
\eqref{squareineq}, the fourth moment on this set is at most
$L^{-1+o(1)}\delta^{1/4}|E|$.

In the remaining case $\big||\ell_z|-|\ell_w|\big|\le cg^2$.
Since $\ell$ is a unit vector, both lengths are bounded below.
Write $\alpha_1=\arg\ell_z$, $\alpha_2=\arg\ell_w$ and
$n_i=(e^{i\beta_i},e^{i\eta_i})$. For every active index $i$,
the bound $|\ell\cdot n_i|\lesssim\delta$ gives
\[
 |\cos(\beta_i-\alpha_1)+\cos(\eta_i-\alpha_2)|\lesssim g^2 .
\]
Set $\theta_i'=\beta_i-\eta_i$ and $\gamma_i'=\beta_i+\eta_i$.
Factoring the sum gives
\[
 \left|\cos\frac{\theta_i'-\alpha_1+\alpha_2}{2}\,
        \cos\frac{\gamma_i'-\alpha_1-\alpha_2}{2}\right|\lesssim g^2 .
\]
At least one factor has modulus $O(g)$. Thus for the fixed parent
there are two arcs $I_Q^\theta,I_Q^\gamma$, common to the whole
cube $Q$, such that for every active index $i$,
\[
 \theta_i'\in I_Q^\theta \qquad\text{or}\qquad
 \gamma_i'\in I_Q^\gamma .
\]
The arcs have radius $Cg$ and centres $\alpha_1-\alpha_2+\pi$ and
$\alpha_1+\alpha_2+\pi$, respectively, modulo $2\pi$. The choice
of alternative may depend on $i$, and both may hold.

By \eqref{angles} the preimages of these arcs in the parent have
lengths $O(g)$ in $\theta$ and $O(bg)$ in $\gamma$, respectively.
Enlarge them by $C\delta^8$ and $Cb\delta^8$ to account for the
angular errors in the representatives $n_i$. Use the same fine grids
for all children of $a$. Let $J_Q$ index the fine $\theta$ intervals
meeting the first enlarged arc and let $\mathcal C_Q$ consist of the
children meeting the second in $\gamma$. Since the child mesh is $bg$,
$\#\mathcal C_Q=O(1)$. Every active piece whose $\theta$ index lies
outside $J_Q$ belongs to a child in $\mathcal C_Q$.

Let $S_Q(a)$ be the sum over the $\theta$ indices in $J_Q$, with
all other indices unrestricted within $a$. Define $S_Q(c)$ in
the same way for a child $c$. On $Q$ the partition of unity gives
\[
 F_a=S_Q(a)+\sum_{c\in\mathcal C_Q}(F_c-S_Q(c))
                              +O_{N_0}(\delta^{14}).
\]
Subtracting $S_Q(c)$ removes the part of $F_c$ already included in
$S_Q(a)$. The omitted pieces are all inactive and number at most
$C_{N_0}\delta^{-16}$. In each $S_Q$ the fine $\gamma$
partition sums to one and the remaining angular factor is bounded
by one on a set of length $O(g)$. By Lemma~\ref{arc} each $S_Q$
is $O_{N_0}(M^C g)$. Consequently
\begin{equation}\label{child}
 |F_{\rm par}|\le C\max_{\rm child}|F_{\rm child}|+L^{o(1)}g .
\end{equation}

\begin{proof}[Proof of Proposition~\ref{narrow}]
Let $\mathcal O=\Omega\times I'$ and put
\[
 B_j=\sum_{a\in\mathcal A_j}\int_{\mathcal O}|F_a|^4\dd Z.
\]
For each $a$ partition $\mathcal O$ first by the original half-open
$Z$-cubes of side $R/(Lb)$, then by the inverse images of the
half-open $R$- and $T$-grids in the corresponding coordinates.
Use the intersections with the preceding cells at each stage.
Call the resulting disjoint sets $D_{a,Q}$, including the coarser
indices in $Q$. We determine the active indices by the condition
$\sup_{2Q}|F_i|>u_*$ on the full doubled cube. Assign $D_{a,Q}$
to the transverse class if four active directions satisfy
$|\det(n_{i_1},\ldots,n_{i_4})|\ge\delta^4$. For all
other cells use the single normal fixed above. Assign the cell
to the nontangent class if the hypothesis of Lemma~\ref{section}
holds and to the tangent class otherwise. This partition may
depend on $a$.

First remove $\{|F_a|\le g^{1/2}\}$ in each parent. Its contribution
over all parents is at most $g\sum_a\|F_a\|_2^2\lesssim_{N_0}
gL^{-1}|E|$. Write $D^+_{a,Q}$ for the remaining parts.
On transverse cells use $\sup_a\|F_a\|_\infty^4\ls1$ and the
summed volume bound following \eqref{volume}. The contribution
is $\ls R^{-1/96}L^{-1}|E|$.

On a nontangent cell let $W_Q$ be supported on $2Q$ and equal
to one on $Q$. The error $O_{N_0}(\delta^{14})+\negl$ above is
$o(g^{1/2})$. Hence $|F_a|\le 2|P(W_Q F_a)|$ on $D^+_{a,Q}$.
By \eqref{slab}, after restoring the Jacobian,
\[
 \sum_{a,Q\ {\rm nontangent}}\int_{D^+_{a,Q}} |F_a|^4\dd Z
 \ls \delta^{1/4}\sum_{a,Q}\int |W_Q(s(Z))F_a(Z)|^2\dd Z+\negl
 \ls \delta^{1/4}L^{-1}|E|.
\]
Here the last step uses the overlap just proved and
\eqref{generation:energy}. The negligible terms are summable
by \eqref{bad}, since the total number of cells is polynomial in $L$.

On tangent cells the additive error in \eqref{child} divided by
$g^{1/2}$ is $O_{N_0}(M^Cg^{1/2})=o(1)$. Absorbing it and then
dropping the selection of children gives
\[
 \sum_{a,Q\ {\rm tangent}}\int_{D^+_{a,Q}}|F_a|^4\dd Z
 \le C_{N_0}\sum_a\sum_{c\ {\rm child\ of}\ a}
                           \int_{\mathcal O}|F_c|^4\dd Z
 = C_{N_0}B_{j+1}.
\]
We used disjointness for fixed $a$ and the unique parent of an
indexed product. Thus, for $0\le j<N_0$,
\begin{equation}\label{generation:rec}
 B_j\le C_{N_0} B_{j+1}+L^{-1+o(1)}|E|
                 (g+R^{-1/96}+\delta^{1/4}).
\end{equation}
The bracket is $O(L^{-\epsilon_0})$ with
$\epsilon_0=\min(9/(20N_0),1/9600,45/(4N_0))>0$.
Iteration costs a fixed geometric sum of powers of $C_{N_0}$.
The accumulated error is $o(B_0)$ by \eqref{bad}. This proves
the first assertion of \eqref{last}, and \eqref{generation:energy}
gives the second.
\end{proof}

\section{Incidences in position and frequency}\label{sec:incidence}
We now use the width $h$ obtained in Proposition~\ref{narrow}.
Our incidence relation joins two sets of cells in five-dimensional
spaces. A cell $P$ specifies a circle and an angular window. A cell
$Y$ specifies a point of $\HH$ and a normalized horizontal covector.

\subsection{Marked circles}
There is a threshold $\lambda_*=L^{-o(1)}\le1$ such that
\[
 L\sum_a\int_{(\Omega\times I')\cap\{|F_a|\ge\lambda_*\}}
                         |F_a|^2\dd Z\gs |E|.
\]
Indeed take $\lambda_*^2$ equal to half the ratio of the fourth
moment in \eqref{last} to the global sum of squared norms, capped at
one. The low values account for at most half the fourth moment.
On the complement use $\|F_a\|_\infty\ls1$.

Divide $\Omega\times I'$ into portions of cubes of side $h$. Pair
each such cube with a window $a$ of width $h$ to form a cell $P$.
Write its centre as $(x_P,u_P,r_P,\gamma_a)$, using $r_P=2\sqrt{q_P}$
at the centre of the full cube and the centre $\gamma_a$ of the
last angular interval. Put
\begin{equation}\label{weight}
 \nu_P=L\int_{P\cap\{|F_a|\ge\lambda_*\}} |F_a|^2\dd Z .
\end{equation}
Only cells of positive weight are retained. Thus
$|E|\ls\sum_P\nu_P\lesssim |E|$.

Use an equally spaced grid of mesh comparable to $h$ on the
$\phi$ circle, with centres $\phi_j$ and a smooth partition
subordinate to fixed enlargements of its intervals. Write
$F_a=\sum_j F_{aj}=\sum_j T_{aj}f$. Retain only intervals meeting
the frequency support. Thus $|\sin\phi_j|\gtrsim1/M$ and the
centres lift to a common slightly enlarged quadrant.
In the $j$th term, $\theta$ is within $O(h)$ of
$\theta_{aj}=\gamma_a-2\phi_j$. Lemma~\ref{arc} gives
\begin{equation}\label{short}
 \|T_{aj}\|_{\infty\to\infty}\lesssim M^C h .
\end{equation}

\subsection{Points and covectors}
For each pair $(P,j)$ form
\begin{equation}\label{inc}
 y=x_P+r_Pe^{i\theta_{aj}},\qquad
 v=u_P+\om(x_P,y),\qquad
 p=(\cot\phi_j-i)(y-x_P).
\end{equation}
Let $Y(P,j)$ be the cell of the standard $h$-grid in
$\C\times\R\times\C$ containing $(y,v,p)$. Its centre is
$(y_Y,v_Y,p_Y)$. In these coordinates $c\le|p_Y|\le CM$.
Before rounding, the inverse at fixed $\phi$ is
\begin{equation}\label{back}
\begin{split}
 y-x&=p\sin\phi\,e^{i\phi},\qquad r=|p\sin\phi|,\\
 u&=v-\om(x,y),\qquad
 \gamma=\arg(p\sin\phi)+3\phi .
\end{split}
\end{equation}
In particular the sign of $\sin\phi$ is included in the argument.
Use half-open cells for rounding. For a fixed $Y,j$ the exact
preimages under \eqref{back} of points in $Y$ have diameter
$CM^C h$ using the circle metric in $\gamma$. Indeed $|p|\gtrsim1$,
$|\sin\phi_j|\gtrsim M^{-1}$ and all the other factors in
\eqref{inc}--\eqref{back} and their first derivatives are $O(M^C)$.
The change from $r$ to $q$ is bi-Lipschitz on the fixed interval.
A ball of radius $CM^Ch$ contains at most $C(1+CM^C)^5$ grid
centres in these coordinates. Each last angular interval occurs
in at most $C^{N_0}$ products. Thus
\[
 \#\{P:Y(P,j)=Y\}\le C_{N_0}M^{C'},\qquad
 \#\{(P,j):Y(P,j)=Y\}\le C_{N_0}M^{C'}h^{-1}.
\]
In the forward direction each $(P,j)$ specifies exactly one $Y$.

For each cell $Y$ multiply $f$ by a smooth cutoff $\zeta_Y$ in
$(y,v)$ centred at $(y_Y,v_Y)$, of width $C_0 h$, equal to one
on the half-sized box. Use the same cutoff for all $p_Y$ at a given
position. Next apply a smooth Euclidean Fourier multiplier in
$(\xi,\lambda)$, equal to one on the central band of \eqref{chirp}
and supported in a slightly larger band of the same sign in the
central variable. In the horizontal variables use the restriction
\begin{equation}\label{cov}
 |2\xi/\lambda-i y_Y-p_Y|\le C_1 M^{C_1}h ,
\end{equation}
with cutoff equal to one on the half-sized region. Take $C_0$ and
then $C_1$ sufficiently large. Denote the result by $f_Y$ and put
$m_Y=\|f_Y\|_2^2$. In the coordinates
\[
 \lambda/K,\qquad
 \frac{2\xi-\lambda(i y_Y+p_Y)}{K C_1 M^{C_1}h}
\]
the symbol is uniformly smooth with bounded support since $|\lambda|/K$
is bounded below. Its kernel has bounded $L^1$ norm. The position
cutoffs have bounded overlap over distinct positions, and at each
position the frequency cutoffs have overlap $O(M^C)$. Plancherel
and the volume of the frequency support give
\begin{equation}\label{cellmass}
 \sum_Y m_Y\lesssim M^C|E|,\qquad
 \|f_Y\|_\infty\lesssim1,\qquad
 \|f_Y\|_\infty^2\lesssim M^C L^3h^2m_Y.
\end{equation}

\begin{lemma}\label{replace}
For $Z$ in the space-time part of $P$,
\begin{equation}\label{replacement}
 F_{aj}(Z)=T_{aj}f_{Y(P,j)}(Z)+\negl .
\end{equation}
For any subset $\mathcal J$ of the angular indices at $P$,
\begin{equation}\label{subsum}
 L\left\|\sum_{j\in\mathcal J}T_{aj}f_{Y(P,j)}\right\|_2^2
 \lesssim M^C h\sum_{j\in\mathcal J} m_{Y(P,j)}.
\end{equation}
The norm in \eqref{subsum} is over all space-time.
\end{lemma}
\begin{proof}
Fix $P,j$, write $Y=Y(P,j)$, and let $a_{aj}$ denote the
combined angular symbol. We give the errors before summing over $j$.

\smallskip
\noindent\emph{Position.}
Write $d_1=u+\om(x,y)-v$, $d_2=q-|x-y|^2/4$. In the kernel
of $T_{aj}$ the phase is $\lambda d_1+\tau d_2$. Each derivative
in $(\lambda/L,\tau/L)$ costs $O(M^C/h)$ on the annulus.
Integrating by parts along the larger component of $(d_1,d_2)$
and using the trivial estimate at the origin gives
\[
 |K_{aj}(Z;y,v)|\le C_N L^2
 \left(1+\frac{Lh(|d_1|+|d_2|)}{M^C}\right)^{-N}
 \ind_{\{|\theta-\theta_{aj}|\le C h,\ |x-y|\in\supp\rho\}} .
\]
When $|d_1|+|d_2|\le h$, the radius differs from $r_P$ by $O(h)$.
The angular restriction then gives $|y-y_Y|\lesssim h$ by
\eqref{inc}, and bilinearity gives $|v-v_Y|\lesssim h$.
Choose $C_0$ so that $\zeta_Y=1$ here. The supremum of the
kernel times $1-\zeta_Y$ is $O_N(L^2M^{CN}(Lh^2)^{-N})$.
This is negligible against $\|f\|_1\le1$ since $Lh^2=L^{1/10}$.

\smallskip
\noindent\emph{Covector.}
Let $b_Y$ be a horizontal cutoff equal to one on twice the
horizontal box of $\zeta_Y$ and supported on its triple, and let
$\mu_Y$ be the multiplier in \eqref{cov}. Put $g_Y=\zeta_Yf$.
In $T_{aj}(b_Y g_Y)$ invert the Fourier transform of $g_Y$.
The central frequency is $\lambda$ and the horizontal integral is
\[
 I(\xi,\lambda,\tau)=\int e^{i\Phi(y)}
            b_Y(y)\rho(|y-x|)a_{aj}(\theta,\phi)\dd y,\qquad
 \Phi=y\cdot\xi+\lambda\om(x,y)-\tau|x-y|^2/4.
\]
On its amplitude support,
\[
 \frac{2\nabla_y\Phi}{\lambda}
 =\frac{2\xi}{\lambda}-i y_Y-p_Y+
       i(y_Y-y)+p_Y-(\cot\phi-i)(y-x).
\]
The last two terms $i(y_Y-y)$ and
$p_Y-(\cot\phi-i)(y-x)$ together are $O_{C_0}(M^2h)$,
by \eqref{inc} and $|(\cot\phi)'|\lesssim M^2$.
The central cutoff is one on the band. Thus wherever
$1-\mu_Y\ne0$, choosing $C_1$ after $C_0$ and using
$|\lambda|\gtrsim L/M$ gives $|\nabla_y\Phi|\gtrsim Lh$.
For $|\xi|\ge C L$ we also have $|\nabla_y\Phi|\gtrsim|\xi|$,
since $x,y$ are in a bounded set.

Rescale $y=y_Y+h z$. Derivatives of the rescaled amplitude are
bounded at every fixed order, the Hessian has norm $O(Lh^2)$
and all higher phase derivatives vanish. Repeated integration
with the normalized gradient gives, on the frequency bands,
\[
 |(1-\mu_Y) I|\lesssim_N h^2 (Lh^2)^{-N}
                               (1+|\xi|/L)^{-N}.
\]
Indeed the gradient in $z$ is bounded below by
$cLh^2(1+|\xi|/L)$, so the coefficients of the integration operator
and their derivatives gain its reciprocal at each step.
Since $\|\widehat g_Y\|_\infty\le\|g_Y\|_1\le1$, integration
in $\xi,\lambda,\tau$ costs at most $C_N L^4$ for $N>2$.
This bounds the kernel error from inserting $\mu_Y$, uniformly
for $Z$ in the prescribed cell. We have obtained $T_{aj}(b_Y f_Y)$.

\smallskip
\noindent\emph{Removal of the auxiliary cutoff.}
Put $D_Y=i y_Y+p_Y$, $b_*=K C_1M^{C_1}h$. In the two normalized
coordinates preceding \eqref{cellmass} the symbol is supported in
a fixed box and has bounded derivatives of every fixed order.
The kernel estimate in Section~\ref{sec:pre} gives
\[
 |\check\mu_Y(z,t)|\lesssim_N K b_*^2
   (1+b_*|z|+K|t+D_Y\cdot z/2|)^{-N}.
\]
Integrating first in $t$ removes the shear with no cost. Its mass
on $|z|\ge ch$ is $O_N((1+b_*h)^{3-N})$, negligible since
$b_*h\gtrsim Lh^2/M$. The support of $g_Y$ is separated horizontally
by at least $ch$ from that of $1-b_Y$. Thus
$\|(1-b_Y) f_Y\|_\infty=\negl$. Use \eqref{short} to conclude
\eqref{replacement}.

\smallskip
\noindent\emph{Almost orthogonality.}
Put $g_j=f_{Y(P,j)}$ and let $I_j(\lambda)$ be the allowed set
of $\tau$ in the $j$th angular sector. At each $(\lambda,\tau)$
there are $O(1)$ indices, by the partition in $\phi$ alone.
Since $\tau=\lambda\cot\phi$, we have
$|I_j(\lambda)|\lesssim|\lambda| M^2 h\lesssim LM^2h$.
For fixed $(\lambda,\tau)$ the horizontal operator has norm
$O(L^{-1})$ by the single-symbol estimate in the proof of
Lemma~\ref{square}, with $d=h$. Plancherel and Cauchy--Schwarz
over the overlapping sectors give
\begin{align*}
 L\Big\|\sum_{j\in\mathcal J}T_{aj}g_j\Big\|_2^2
 &\lesssim L\sum_{j\in\mathcal J}\int\!\int_{I_j(\lambda)}
   L^{-2}\|\widehat{g_j}_u(\cdot,\lambda)\|_2^2\dd\tau\dd\lambda\\
 &\lesssim M^2 h\sum_{j\in\mathcal J}\|g_j\|_2^2.
\end{align*}
This proves \eqref{subsum} without an orthogonality assumption
on the $g_j$, even if a cell $Y$ occurs several times.
\end{proof}

\subsection{A subgraph with many angles at each vertex}
For each permitted label $j$ draw an edge from $P$ to $Y(P,j)$.
Sums indexed by $j$, in particular those in \eqref{subsum} and
\eqref{deletion}, count edges with multiplicity. If several labels
at $P$ lead to the same $Y$, its mass $m_Y$ occurs once for each
such label. In $\sum_Y m_Y$ and in the vertex counts $N_P,N_Y$
each vertex occurs only once. A given label occurs at most once
at $P$ and at most $D$ times at $Y$, with $D$ chosen below.

\begin{lemma}\label{prune}
There is a nonempty subgraph in which every vertex has at least
$L^{-o(1)}h^{-1}$ distinct incident labels. The number $n_P$ of
vertices corresponding to marked circles satisfies
\begin{equation}\label{count}
 n_P\ls L^3h^2|E|.
\end{equation}
\end{lemma}
\begin{proof}
Choose $D=L^{o(1)}$ tending to infinity so that
\[
 \sum_P\nu_P\ge |E|/D,\quad \sum_Y m_Y\le D|E|,\quad
 \lambda_*\ge D^{-1},\quad
 \|T_{aj}\|_{\infty\to\infty}\le Dh,\quad \#\{j\}\le D/h.
\]
Enlarge $D$ to dominate the constants in \eqref{cellmass} and
\eqref{subsum}, including the powers of $M$, as well as
$\|f_Y\|_\infty$ and the multiplicity at each fixed $(Y,j)$.
Thus the degree at $Y$ is at most $D^2/h$.
Call $Y$ effective if $\|f_Y\|_\infty\ge D^{-6}$. Its mass is
at least $D^{-13}L^{-3}h^{-2}$ by \eqref{cellmass}, whence
\begin{equation}\label{effective}
 \#\{Y\text{ effective}\}\le D^{14}L^3h^2|E|.
\end{equation}
Keep the weights $\nu_P$ fixed as we delete edges.
The sum of ineffective terms in \eqref{replacement} has modulus at most
$D^{-4}$ apart from negligible errors. Deleting any further set $J_0$
of at most $D^{-5}/h$ indices costs at most $D^{-3}$. On the set
in \eqref{weight} the remaining sum thus has modulus at least
$|F_a|/2$. By \eqref{subsum}, for every such deletion,
\begin{equation}\label{deletion}
 \nu_P\le 4Dh
   \sum_{\substack{j\notin J_0\\Y(P,j)\text{ effective}}} m_{Y(P,j)} .
\end{equation}

Retain the edges to effective vertices $Y$ for which
$m_Y\ge D^{-5}\nu_P$. Each $P$ has at least $D^{-5}/h$ such edges.
Indeed, if there were fewer, we could take their labels as $J_0$
in \eqref{deletion}. The remaining sum would have at most $D/h$
terms, each less than $D^{-5}\nu_P$, giving the contradiction
$\nu_P\le 4D^{-3}\nu_P$.

For $t>0$ put
\[
 \mathcal P_t=\{P:\nu_P\ge t\},\qquad
 \mathcal Y_t=\{Y\text{ effective}:m_Y\ge D^{-5}t\}.
\]
Integrating the two vertex counts gives
\begin{align*}
 \int_0^\infty \#\mathcal P_t\dd t
   &=\sum_P\nu_P\ge |E|/D,\\
 \int_0^\infty \#\mathcal Y_t\dd t
   &=D^5\sum_{Y\text{ effective}}m_Y\le D^6|E|.
\end{align*}
Hence for some $t$ we have $N_P=\#\mathcal P_t>0$ and
$N_Y=\#\mathcal Y_t\le 2D^7N_P$. Every retained edge from
$\mathcal P_t$ ends in $\mathcal Y_t$. Let $m$ be the number of these
edges. Counting them from the two sides gives
\[
 \frac{D^{-5}N_P}{h}\le m\le\frac{D^2N_Y}{h}.
\]
It follows from \eqref{effective} that
$N_P\le D^7N_Y\le D^{21}L^3h^2|E|$, which proves \eqref{count}
for every subgraph of this graph.

Successively delete vertices whose current degree is less than
the fixed threshold
\[
 \rho_*=\frac{m}{2(N_P+N_Y)}
       \ge \frac{D^{-5}}{2h(1+2D^7)} .
\]
At most $m/2$ edges are lost, so the remaining graph is nonempty.
At each surviving $P$ the incident labels are distinct. At each
surviving $Y$ a label occurs at most $D$ times. Thus every vertex
has at least $\rho_*/D\ge 1/(6D^{13}h)$ distinct incident labels,
as required since $D=L^{o(1)}$.
\end{proof}

\section{The endpoint map}\label{sec:endpoint}
We next show that the degree bound in Lemma~\ref{prune} forces
more cells of marked circles than \eqref{count} permits. First
ignore rounding. Pass from one marked circle to another through
a common point and covector. Denote the two angles by $\phi,\phi'$
and put
\[
 s=\cot\phi,\qquad t=\phi'-\phi.
\]
Here $s$ is a scalar, unrelated to the coordinates in \eqref{space}.
As the sines of the two angles have the same sign,
\eqref{inc}--\eqref{back} give
\begin{equation}\label{step}
\begin{split}
 r'&=r(\cos t+s\sin t),\qquad \gamma'=\gamma+3t,\\
 \Delta x&=e^{i\gamma}(r e^{2it}-r'e^{it}),\qquad x'=x+\Delta x,\\
 u'&=u+\om(x,\Delta x)+\tfrac12 rr'\sin t .
\end{split}
\end{equation}
In fact $y-x=r e^{i(\gamma-2\phi)}$ and
$y-x'=r'e^{i(\gamma-2\phi+t)}$. Their difference is
$-r(s-i)e^{i(\gamma+t)}\sin t$, giving the expression for $\Delta x$.
The change in height is $-\om(\Delta x,y)$, which gives the last
line of \eqref{step}. For the discrete relation each passage incurs
an error $O(M^C h)$ by the Lipschitz bounds after \eqref{back}.
A fixed number of passages has the same bound with a possibly
different exponent of $M$.

The maps \eqref{step} commute with left translations, group dilations
acting also on $r$, and rotations acting also on $\gamma$. As the
initial radius lies in a fixed compact subinterval of $(0,\infty)$,
normalizing the initial point to $(0,0,1,0)$ changes five-dimensional
volume by a bounded factor in either direction. Iterate \eqref{step}
three times and write
\[
 \Psi(s_1,t_1,s_2,t_2,s_3,t_3)=(\operatorname{Re}x,
                  \operatorname{Im}x,u,r,\gamma)
\]
for the final point, lifting the angle to the real line.

\begin{lemma}\label{minor}
The minor
\[
 J=\det\partial_{(s_2,s_3,t_1,t_2,t_3)}\Psi
\]
is not identically zero. At $s_i=1$, $t_i=\pi/2$ for $1\le i\le3$
it equals $-96$.
\end{lemma}
\begin{proof}
Use the intermediate radii $r_1,r_2,r_3$ temporarily as independent
variables instead of $s_1,s_2,s_3$. At $r_i=1$ and $t_i=\pi/2$,
where $s_i=1$, the three horizontal displacements are
$-1-i,-1+i,1+i$. Differentiating \eqref{step}, with rows indexed
by $r_1,r_2,r_3,t_1,t_2,t_3$ and columns by
$\operatorname{Re}x,\operatorname{Im}x,u,r,\gamma$, gives
\begin{equation}\label{matrix}
 \begin{pmatrix}
  0&0&2&0&0\\
  0&0&2&0&0\\
  0&1&3/2&1&0\\
 -5&-2&2&0&3\\
 -5& 2&4&0&3\\
 -1& 2&2&0&3
 \end{pmatrix}.
\end{equation}
For instance, writing $d_j$ for the $j$th displacement, the third
column is obtained by differentiating
\[
 u=\tfrac12\sum_{j=1}^3 r_{j-1}r_j\sin t_j+
          \sum_{k<j}\om(d_k,d_j),\qquad r_0=1.
\]
Deleting the first row gives determinant $-96$. The derivative of
the radii with respect to the $s_i$ is lower triangular with diagonal
$r_{i-1}\sin t_i=1$ at this point. Holding $s_1$ fixed when
differentiating in $t_1$ adds a multiple of the first row, which
equals the second. All other corrections to the angular rows are
combinations of the retained radial rows. Hence $J=-96$ as well.
The evaluation point need not be in the quadrant of the frequency
cutoffs.

\end{proof}

\subsection{Small values of the minor}

\begin{lemma}\label{mixed:lemma}
Let $P$ be a nonzero polynomial in $k$ real variables and a
trigonometric polynomial in $l$ angular variables. Suppose its
degree in each real variable and the absolute Fourier indices in
each angular variable are at most $m\ge1$. Put $n=k+l\ge1$ and
$B_D=[-D,D]^k\times[-2\pi,2\pi]^l$. For $D\ge2$ and $0<\eta<1$,
\[
 |\{x\in B_D:|P(x)|\le\eta\}|
     \le C_P D^n\eta^{1/(2^n m)} .
\]
\end{lemma}
\begin{proof}
On $[-D,D]$, a set of length $a>0$ contains $m+1$ points with
pairwise distances at least $a/(4m+4)$, by successively removing
intervals of twice this length. If $|P|\le\eta$ there, Lagrange
interpolation at these points bounds every coefficient by
$C_m(1+D)^m\eta a^{-m}$. Hence a coefficient of modulus $b>0$
implies $a\le C_mD(\eta/b)^{1/m}$. For the angular variable split
the interval into four intervals of length $\pi$ and take one
containing at least a fourth of the set. Multiply by $e^{imt}$
to obtain a polynomial of degree at most $2m$ in $e^{it}$. Use
$2m+1$ points and $|e^{it}-e^{it'}|\ge 2|t-t'|/\pi$ on that
interval. The coefficient bound becomes $C_m\eta a^{-2m}$.
Thus in both cases the one-dimensional estimate
$C_mD(\eta/b)^{1/(2m)}$ holds, using the full interval if $\eta>b$.

This proves the assertion for $n=1$. For $n>1$, expand in the last
variable and choose a coefficient $Q$ that is not identically zero
in the first $n-1$ variables. On $|Q|\le\sqrt\eta$, the induction
hypothesis times the length of the last interval gives the claimed
bound. On its complement each last-variable section has length at
most $C_mD\eta^{1/(4m)}$. Integrating over the other variables
proves the result, including the stated dependence on $D$.
\end{proof}

Formula \eqref{step} gives polynomial and trigonometric polynomial
expressions for the first four coordinates of $\Psi$. The fifth
is linear in the lifted angles, so its derivatives are constant.
Lemma~\ref{minor} and Lemma~\ref{mixed:lemma} therefore give,
for fixed $C,c>0$ and $D\ge2$,
\begin{equation}\label{sublevel}
 \big|\{ |s_i|\le D,\ |t_i|\le2\pi,\ |J|\le\eta\}\big|
            \le CD^C\eta^c .
\end{equation}

\subsection{From the graph to the endpoint set}
Let $\mathcal P_{\rm end}$ be the surviving marked-circle vertices
of Lemma~\ref{prune}. Fix an initial vertex $P_0$ with centre
$(X_0,r_0,\gamma_0)$. Write $\mathcal N$ for left translation by
$X_0^{-1}$ followed by rotation through $-\gamma_0$ and dilation
by $r_0^{-1}$, transforming the radius and angle as above.
Before lifting the angle take distances modulo $2\pi$.

\begin{lemma}\label{paths}
For $D=C M^C\ge2$ with a suitable fixed constant there exists a
compact set $U$ in the parameter box of \eqref{sublevel} with
$|U|\ge L^{-o(1)}$ and
\begin{equation}\label{cover:end}
 \Psi(U)\subset
 \bigcup_{P'\in\mathcal P_{\rm end}}\ \bigcup_{|k|\le C}
 B\big(\widetilde P'+2\pi k\,\mathbf e_5,CM^Ch\big).
\end{equation}
Here $\widetilde P'$ is the centre of $P'$ transformed by
$\mathcal N$, with angle in $[-\pi,\pi)$, and $\mathbf e_5$
is the last coordinate vector.
\end{lemma}
\begin{proof}
At every vertex and for each incident label select one of the
edges carrying that label for departure from this vertex. No
compatibility of these choices at opposite ends is required.
Starting from $P_0$, form all walks of length six by this rule.
Every word of labels determines its walk, and every prefix has
at least $h^{-1}L^{-o(1)}$ continuations. There are therefore at
least $h^{-6}L^{-o(1)}$ distinct words.

Lift the angular centres to one slightly enlarged quadrant. Replace
each by a closed interval of length $c_0 h$, with $c_0$ less than
the normalized separation of the centres. The resulting products
for distinct words are disjoint. All angles have sines of the same
sign and modulus $\gtrsim M^{-1}$, since $Mh=o(1)$. Their total
six-dimensional volume is at least $L^{-o(1)}$. On each consecutive
pair the change
\[
 (\phi,\phi')\longmapsto(\cot\phi,\phi'-\phi)
\]
is injective on the whole lifted interval and has absolute Jacobian
$\csc^2\phi\ge1$. The image of the union under the three changes
is a compact set $U$ with the required measure and coordinate bounds.

To prove the inclusion, let $P_i$ be the successive marked-circle
vertices along one walk, and $Y_i$ the intermediate cells, $1\le i\le3$.
Denote the exact maps in \eqref{inc} and \eqref{back} by
$I_\phi$ and $J_{\phi'}$, using unrounded coordinates. For the
two centre angles $\phi_i^0,(\phi'_i)^0$ both
$I_{\phi_i^0}(P_{i-1})$ and $I_{(\phi'_i)^0}(P_i)$ lie in $Y_i$,
where vertices here denote their centres. Their distance is $O(h)$.
For every pair in the corresponding intervals, the derivative
bounds following \eqref{back} consequently give
\[
 \dist\big(J_{\phi'_i}I_{\phi_i}(P_{i-1}),P_i\big)\le CM^Ch.
\]
The map on the left is precisely one step of \eqref{step}.
Its Lipschitz constant near the marked centres is $CM^C$ by
that formula. Hence the errors of the exact walk from the successive
centres satisfy $d_i\le CM^C(d_{i-1}+h)$, $d_0=0$. Since there are
only three steps and $M^Ch=o(1)$ for every fixed $C$, the walk
stays in a fixed enlargement of the coordinate region, away from
radius zero. Thus $d_3\le C'M^{C'}h$. The normalization $\mathcal N$
has bounded differential there and commutes with the step. The
lifted final angle is $3(t_1+t_2+t_3)$, of bounded magnitude.
This proves \eqref{cover:end}.
\end{proof}

\begin{lemma}\label{inverse:volume}
Let $\mathcal R\subset[-D,D]^5$ be a rectangular box, $D\ge1$.
Suppose $\Phi$ is $C^2$ on a neighbourhood of $\mathcal R$ with
$\|d\Phi\|,\|d^2\Phi\|\le B$, $B\ge1$. If $A\subset\mathcal R$
is compact and $|\det d\Phi|\ge\eta$ on $A$, $0<\eta\le1$, then
\[
 |\Phi(A)|\ge c\,\eta\,|A|\left(\frac{\eta}{DB^5}\right)^5 .
\]
\end{lemma}
\begin{proof}
At any $x_0\in A$ the smallest singular value of $d\Phi(x_0)$
is at least $\eta/B^4$. Intersect $\mathcal R$ with cubes of side
$\eta/(4\sqrt5 B^5)$. One of the $O((DB^5/\eta)^5)$ intersections
contains at least the reciprocal of this number times $|A|$.
Pick $x_0$ in its intersection with $A$ when $|A|>0$.
Throughout the convex cell, the differential differs from
$d\Phi(x_0)$ in norm by at most $\eta/(4B^4)$. Integrating this
difference over each line segment gives
$|\Phi(x)-\Phi(y)|\ge\eta |x-y|/(2B^4)$ there.
The map is injective on this cell. Change of variables on the part
of $A$ in the cell gives the asserted estimate.
\end{proof}

\begin{proof}[Completion of the proof of Proposition~\ref{local}]
Take $U,D$ from Lemma~\ref{paths}, enlarging $D$ to at least $2\pi$.
In \eqref{sublevel} choose
$\eta=\min\{1/2,(|U|/(4CD^C))^{1/c}\}=L^{-o(1)}$.
At least half of $U$ has $|J|\ge\eta$. By Fubini some fixed
$s_1$ gives a compact section $A$ of this good set with
$|A|\ge |U|/(4D)$. The restriction of $\Psi$ to the corresponding
five-dimensional box has its first two derivative norms bounded by
$B=CD^C$ by \eqref{step}. Its Jacobian is $J$.
Lemma~\ref{inverse:volume} gives $|\Psi(U)|\ge L^{-o(1)}$.

On the other hand \eqref{cover:end} and \eqref{count} give
\[
 |\Psi(U)|\ls n_P h^5\ls L^3 h^7 |E|\le L^{-3/20},
\]
where the last bound on $L^3h^7|E|$ uses $|E|\le1$. This is a
contradiction. Thus \eqref{bad} is impossible and \eqref{goal}
holds for some $c>0$.
\end{proof}

\section{The maximal estimate}\label{sec:global}
We first take the supremum at a fixed dyadic pair $(H,K)$, then
sum over dilations of the group. Keeping the two operations separate
avoids a loss from counting the radius intervals.

\subsection{One interval of radii}
Define $T_{H,K}f(X)=\sup_{q\in I}|F(X,q)|$. We claim that for
$2<p<\infty$ and some $b_p>0$,
\begin{equation}\label{unit}
 \|T_{H,K} f\|_{L^p(\HH)}\lesssim_p L^{-b_p}\|f\|_{L^p(\HH)} .
\end{equation}
Let $k$ be Schwartz with Fourier transform equal to one on a fixed
interval containing the normalized time frequencies. Then
$F(X,\cdot)=Lk(L\,\cdot)*F(X,\cdot)$. By H\"older's inequality
with the absolute kernel as weight, the part from $I'$ costs a factor
$CL$ in the fourth power after taking the supremum on $I$. The part
from outside $I'$ costs $O_N(L^{-N})$ times the full fourth moment
since $\dist(I,\R\setminus I')>0$. Proposition~\ref{local} and
\eqref{basic} give
\begin{equation}\label{restricted}
 \|T_{H,K} f\|_{L^4(\Omega)}^4\lesssim L^{-c}|E|
     \quad (|f|\le\ind_E,\ |E|\le1).
\end{equation}
The same reproducing formula and \eqref{basic} give a uniform
$L^2$ bound, since $LH L^{-2}\le1$. There is also a uniform
$L^\infty$ bound.

To pass from \eqref{restricted} to a strong bound, suppose first
that $f$ is supported on a set of measure at most one. Fix
$2<p_0<\min(p,4)$. By H\"older between the second and fourth
moments,
\[
 \int_\Omega |T_{H,K}f|^{p_0}
       \lesssim L^{-c(p_0-2)/2}|E|\qquad (|f|\le\ind_E).
\]
For $t>0$ the part of $f$ where $|f|\le c_0t$ contributes at most
$t/2$ by the $L^\infty$ bound if $c_0$ is small. Split the rest into levels
$2^jc_0t<|f|\le2^{j+1}c_0t$, $j\ge0$. Assign these levels thresholds
$c_1t2^{-j\alpha}$ with $\alpha>0$ chosen so that
$(1+\alpha)p_0<p$ and $c_1$ small enough for their sum to be at most
$t/2$. Sublinearity gives
\[
 |\{X\in\Omega:T_{H,K}f(X)>t\}|
 \lesssim L^{-c(p_0-2)/2}\sum_{j\ge0}2^{j(1+\alpha)p_0}
                               |\{|f|>2^jc_0t\}|.
\]
Integration against $pt^{p-1}\dd t$ costs the convergent series
$\sum_{j\ge0}2^{j((1+\alpha)p_0-p)}$. Thus for
$\gamma_p=c(p_0-2)/(2p)>0$,
\begin{equation}\label{tile:local}
 \|T_{H,K}f\|_{L^p(\Omega)}
 \lesssim_p L^{-\gamma_p}\|f\|_p,\qquad |\supp f|\le1 .
\end{equation}
This applies first to bounded functions. Truncation in value gives
the general case, since the kernels at fixed bands are uniformly
in $L^{p'}$ for $q\in I$. The low pass pair $H=K=1$ satisfies
\eqref{tile:local} directly by this kernel bound.

Take $\Omega=[0,1)^2\times[0,1)$ and write $\Gamma=\mathbb Z^2
\times\mathbb Z$ as a set of translation parameters. The tiles
$g\Omega$, $g\in\Gamma$, partition the group. The horizontal
squares partition $\R^2$, and at fixed horizontal position the
central intervals are a translate of the integer grid. The operator
commutes with left translations since in \eqref{chirp} the projections
act in $u,q$ and left translation at fixed $x$ merely translates $u$
and changes the base point. Write
\[
 D_{k,a}=(k+[0,1)^2)\times[a,a+1),\qquad
 f_{g,k,a}(Y)=\ind_{D_{k,a}}(Y)f(gY).
\]
Only $k$ in a fixed finite set $\mathcal K$ occur when estimating
the translated average on $\Omega$, by horizontal support.
For fixed $k,a$ the sets $gD_{k,a}$ partition the group by the
same horizontal and vertical argument. In particular
$\sum_g\|f_{g,k,a}\|_p^p=\|f\|_p^p$.

For $|a|>A_0$ with $A_0$ large and fixed, the central kernel
is evaluated at a displacement of size at least $|a|/2$, since
$|u|$ and $|\om(x,y)|$ are bounded in these coordinates. Its size
is at most $C_N K(1+K|a|)^{-N}$. The time kernel is bounded by
$CH$. Both boxes have volume one. Taking absolute values, then
H\"older, gives a norm bound $C_N L^2(1+|a|)^{-N}$, uniform in
$q$. Define $b_L(a)=L^{-\gamma_p}$ for $|a|\le A_0$ and
$b_L(a)=\min\{L^{-\gamma_p},L^2(1+|a|)^{-N}\}$ otherwise.
Sublinearity and Minkowski in $\ell^p(\Gamma)$ now give
\begin{align}
 \|T_{H,K}f\|_p
 &\le\sum_{k\in\mathcal K}\sum_{a\in\mathbb Z}
    \left(\sum_{g\in\Gamma}\|T_{H,K}f_{g,k,a}\|_{L^p(\Omega)}^p
    \right)^{1/p}\notag\\
 &\lesssim_{p,N} \sum_a b_L(a)\|f\|_p .\label{tile:sum}
\end{align}
For $0<\theta<\gamma_p/(2+\gamma_p)$ the large offsets satisfy
\[
 b_L(a)\le L^{-\gamma_p+(2+\gamma_p)\theta}(1+|a|)^{-N\theta}.
\]
Take $N\theta>1$. This proves \eqref{unit} with
$b_p=\gamma_p-(2+\gamma_p)\theta>0$. One may first take compactly
supported $f$ and then approximate, using the uniform kernel bound
at fixed bands.

\subsection{Summing over radius intervals}
Let $\delta_s(x,u)=(sx,s^2u)$. Choose a nonnegative smooth function
$\varphi$ of integral one supported in the unit ball of the homogeneous
quasi-norm $|(y,v)|_{\HH}=|y|+\sqrt{|v|}$. Write
\[
 \varphi_s=s^{-4}\varphi\circ\delta_{1/s},\qquad
 S_s f(X)=\int f(XY)\varphi_s(Y)\dd Y .
\]
Let $\cH$ be the centred Hardy--Littlewood maximal function over the
left translates of these balls. Its $L^p$ bound for $1<p\le\infty$
follows from the usual covering argument. Indeed the group law gives
a quasi-triangle inequality, and a ball of radius $s$ has volume
$C s^4$. From any finite family one selects disjoint balls in order
of decreasing radius whose fixed dilates cover the union. Applying
this to compact subsets of $\{\cH f>t\}$ gives the weak $(1,1)$
bound. Applying the latter to $f\ind_{\{|f|>t/2\}}$ and integrating
gives the strong bounds.

For $s=2^\ell$ and $s\le r\le2s$, the kernel of $A_r S_s$ is supported
in a ball of radius $Cs$ and bounded by $Cs^{-4}$. Consequently
$|A_rS_s f|\lesssim\cH f$. Decompose $f-S_s f$ by \eqref{chirp}
at the normalized scale. More precisely set
\[
 F^s_{H,K}f(X,q)=\big(T[1](f\circ\delta_s)\big)(\delta_{1/s}X,q),
 \qquad T^s_{H,K}f=\sup_{q\in I}|F^s_{H,K}f(\cdot,q)|.
\]
The Jacobian of $\delta_s$ is $s^4$, so the two norm factors
cancel and \eqref{unit} holds for $T^s_{H,K}$. For any
$g\in C_c^\infty(\HH)$, $q\in I$ and $s>0$, we have
\begin{equation}\label{reconstruct}
 A_{2s\sqrt q}g(X)=\sum_{H,K\ge1} F^s_{H,K}g(X,q).
\end{equation}
Here and below the sum includes both signs of every band above
one, both mixed low and high pairs, and the low pass pair.
In fact the product partitions sum to one on the entire frequency
plane. Before projection the cut-off average of $g\circ\delta_s$
is smooth with compact support in $(u,q)$, locally uniformly in
$x$. Its partial Fourier transform decays to every order there.
Thus the sum converges absolutely and locally uniformly by inversion,
and $\rho(2\sqrt q)=1$ on $I$. This argument is valid separately
for each $s$, in particular for $g=f-S_s f$.
Set $J_L=\lceil6\log_2(2L)\rceil$. For each pair write
\begin{equation}\label{split}
 f-S_s f=(f-S_{s2^{-J_L}}f)+(S_{s2^{-J_L}}f-S_s f).
\end{equation}
For the first term we have the pointwise bound
\begin{equation}\label{veryhigh}
 T^s_{H,K}(f-S_{s2^{-J_L}}f)\lesssim L^{-2}\cH f.
\end{equation}
At $s=1$ the operator at fixed $q$ integrates $f(XY)$ against
\[
 K_q(y,v)=C\,\rho(|y|)\,H\check\psi\big(H(q-|y|^2/4)\big)
                                          K\check\chi(-Kv).
\]
Write $t=2^{-J_L}$, $Z=(z,w)$ and $Y=(y,v)$. In the term with
$S_t f$, change variables from $Y$ to $YZ$ using right invariance
of Lebesgue measure. The kernel of the difference is
\begin{equation}\label{right:diff}
 \int \big[K_q(Y)-K_q(YZ^{-1})\big]\varphi_t(Z)\dd Z,\qquad
 YZ^{-1}=(y-z,v-w-\om(y,z)).
\end{equation}
For $Z$ in this support, $|z|\le t$, $|w|\le t^2$.
If either term is nonzero then $|y|\le C$ and
$|w+\om(y,z)|\le t^2+C t$. Throughout the segment joining the
two arguments the first derivatives are bounded by
$C_N L^3(1+|v|)^{-N}$ by the Schwartz bounds on the two kernels.
The mean value theorem gives a majorant
\[
 C_N tL^3\ind_{\{|y|\le C\}}(1+|v|)^{-N}
 \lesssim_N L^{-2}\ind_{\{|y|\le C\}}(1+|v|)^{-N}.
\]
On a fixed ball this gives $CL^{-2}\cH f(X)$. On shells of group
radius comparable to $2^j$ beyond that ball, $|v|\gtrsim 2^{2j}$
on the horizontal support. The cost is at most
$C_NL^{-2}2^{(4-2N)j}\cH f(X)$, summable for $N>2$. Dilation
commutes with the smoothing at the corresponding scale and with
$\cH$, proving \eqref{veryhigh} for all $s$.

Put $D_j=S_{2^{j-1}}-S_{2^j}$. We use
\begin{equation}\label{diff}
 \sum_{j\in\mathbb Z}\|D_j f\|_p^p\lesssim_p\|f\|_p^p,\qquad 2\le p<\infty .
\end{equation}
For $p=2$, the kernel of $D_jD_k^*$ has $L^1$ norm
$O(2^{-|j-k|})$. Dilate the larger scale to one, use the cancellation
of the smaller kernel, and estimate the first difference of the larger
kernel. Either left or right translation has this bound on the
fixed compact support. For a finite set of indices the product of
$f\mapsto(D_j f)_j$ with its adjoint is therefore bounded on
$\ell^2(L^2)$ by convolution with a summable sequence. This proves
\eqref{diff} at $p=2$. Interpolating the linear map into the product
of Haar measure and counting measure with its trivial $L^\infty$
bound and increasing the finite sets proves \eqref{diff}.

The second term in \eqref{split} is $\sum_{k=0}^{J_L-1}D_{\ell-k} f$.
For each fixed $k$, \eqref{unit} and \eqref{diff} give
\[
 \left\|\sup_\ell T^{2^\ell}_{H,K}(D_{\ell-k}f)\right\|_p
 \le\left(\sum_\ell\|T^{2^\ell}_{H,K}(D_{\ell-k}f)\|_p^p\right)^{1/p}
 \lesssim_p L^{-b_p}\|f\|_p .
\]
Thus the cost of this term is at most $C_p J_L L^{-b_p}\|f\|_p$.
For nonnegative $f\in C_c^\infty(\HH)$ first take $|\ell|\le A$.
Use \eqref{reconstruct} for $f-S_{2^\ell}f$ and the bound for
$A_rS_{2^\ell}f$. The supremum of the sum is bounded by the
sum of the suprema, by local uniform convergence for this finite
set of $\ell$. Apply \eqref{split} separately to each summand.
At most $C(1+\log L)$ signed pairs have $\max(H,K)=L$. The result is
\begin{align*}
 \left\|\sup_{|\ell|\le A}\ \sup_{2^\ell\le r\le 2^{\ell+1}}
                  A_r f\right\|_p
 &\lesssim_p \|f\|_p\left(1+
  \sum_{L\ {\rm dyadic}\ge1}(1+\log L)
             (L^{-2}+J_L L^{-b_p})\right)\\
 &\lesssim_p\|f\|_p .
\end{align*}
Monotone convergence in $A$ proves \eqref{mainbound} on this class.

\subsection{Representatives}
The estimate extends first to nonnegative continuous functions of
compact support by uniform approximation with common compact support,
and then to nonnegative lower semicontinuous functions by monotone
approximation. For any nonnegative measurable $f\in L^p$ and $b>1$
cover $\{f>b^j\}$ by an open set $O_j$. Then
\[
 G=\sum_{j\in\mathbb Z}(b^{j+1}-b^j)\ind_{O_j}\ge f
\]
is lower semicontinuous. With the original level sets the sum is at
most $bf$, and by outer regularity the sum of the weighted $L^p$
errors can be made arbitrarily small. Let $b$ decrease to one.
This gives the bound for the outer $L^p$ norm. In particular every
null set has zero angular measure on all circles about almost every
centre. For a Borel function $f$, choose continuous compactly supported
approximations with summable $L^p$ errors. The same majorants for
their errors show that the averages of the absolute values converge
uniformly in $r>0$ for almost every centre. The supremum there agrees
with the one over positive rational radii and hence is measurable.
This also proves independence of the representative. For $p=\infty$
the bound is immediate for bounded representatives. For a Lebesgue
null set, apply the finite-$p$ conclusion to its intersections with
successive balls. Almost every centre sees zero angular measure
on that set at every radius. Hence the essential supremum bound
also holds for arbitrary representatives, completing the proof of
Theorem~\ref{main}.

\section{Dilates of plane curves}\label{sec:curves}

We prove Theorem~\ref{curves}. Theorem~\ref{main} and the change of
variables in the introduction dispose of the ellipses centred at the
origin. For the remaining curves we use a property of the normals
to the frequency cone. When these normals lie in a hyperplane, the
corresponding frequencies project onto a cone in three dimensions.
Its curvature allows us to use a trilinear estimate on slices.
We first determine when this curvature can vanish identically.

\subsection{The frequency cone}
Write $[x,y]=x_1y_2-x_2y_1$ and $Jx=ix$, so $\om(x,y)=-[x,y]/2$.
For now assume only that $\Sigma$ is smooth with positive curvature
and encloses the origin. Parametrize it counterclockwise by $v(t)$,
$t\in\R/P\mathbb Z$, with $[v,v']=1$. Indeed, from any regular
counterclockwise parametrization we obtain $t$ by integrating
$[v,\partial_\theta v]>0$ against $\dd\theta$. This change preserves
real analyticity. Differentiation gives
\begin{equation}\label{cv:ode}
 v''=-kv,\qquad k=[v',v'']>0.
\end{equation}
Write $\dd\mu_\Sigma(v(t))=m(t)\dd t$. For $y=rv(t)$ set
$j(y)=r$, $t(y)=t$ and $g(y)=j(y)^2/4$. Then
\[
 \nabla g(rv(t))=-\tfrac r2 Jv'(t),\qquad
 (v,v')^\trans D^2g(rv(t))(v,v')=\tfrac12\operatorname{diag}(1,k(t)),
\]
where $(v,v')$ denotes the matrix with the indicated columns.

With $q=r^2/4$ the horizontal phase is
$\lambda\om(x,y)-\tau g(y-x)$. Its $x$-gradient $\zeta$ at
$y-x=rv(t)$ satisfies
\[
 -J(2\zeta-\lambda Jx)/r=\lambda v(t)-\tau v'(t).
\]
Freeze $x,r$ and divide by the frequency scale $L$. In coordinates
with $a=\tau/L$, $b=\lambda/L$ the cone is parametrized by
\begin{equation}\label{cv:cone}
 \Xi(t,a,b)=aU(t)+bV(t),\qquad
 U=(-v',1,0),\quad V=(v,0,1).
\end{equation}
We restrict $(a,b)$ to a fixed compact annulus. A normal $N$ is
specified by its pairing with $\ell=(Y,c_0,d_0)\in\R^4$,
\begin{equation}\label{cv:normal}
 N(t,a,b)\cdot\ell=bA+kaB,\qquad
 A=[Y,v']-d_0,\quad B=[Y,v]-c_0.
\end{equation}
Indeed, $N$ annihilates $U,V$ and $\Xi_t=(akv+bv',0,0)$, and
$|N|\sim |(a,b)|$.

\subsection{The exceptional curves}
Fix a unit vector $\ell$ and denote orthogonal projection onto
$\ell^\perp$ by $\pi_\ell$. Unless $A=B=0$, the condition
$N\cdot\ell=0$ determines the ratio $(a:b)=(A:-kB)$. Temporarily
write $a=A$, $b=-kB$ without normalizing their length, and put
\begin{align}
 Z(t)&=\pi_\ell\Xi(t,a(t),b(t)),\qquad n(t)=N(t,a(t),b(t)),\notag\\
 D_\ell(t)&=a(b'-kd_0)-b(a'-kc_0).\label{cv:D}
\end{align}
Both $Z$ and $n$ belong to $\ell^\perp$. The identity
$Y=[Y,v']v-[Y,v]v'$ gives $\Xi_t=k(\ell-c_0U-d_0V)$, where the
partial derivative holds $a,b$ fixed. It follows that
\[
 Z'=(a'-kc_0)\pi_\ell U+(b'-kd_0)\pi_\ell V,\qquad
 n'\cdot U=-bk,\quad n'\cdot V=ak.
\]
In particular
\begin{equation}\label{cv:jets}
 n\cdot Z=n\cdot Z'=n'\cdot Z=0,\qquad
 n'\cdot Z'=kD_\ell=-n''\cdot Z.
\end{equation}

\begin{lemma}\label{cv:exception}
For a real analytic $\Sigma$, there is a unit vector $\ell$ with
$D_\ell\equiv0$ if and only if $\Sigma$ is an ellipse centred at
the origin.
\end{lemma}
\begin{proof}
Suppose $D_\ell\equiv0$. Since $A'=-k(B+c_0)$ and $B'=A+d_0$,
the identities $A=B=0$ on the whole curve would force $\ell=0$.
Choose a connected open interval where $(A,B)\ne(0,0)$. Membership
of $\ell$ in $\operatorname{span}(U,V)$ would force
$Y=-c_0v'+d_0v$ by the last two coordinates. Pairing with $v',v$
would then give $A=B=0$. Thus $\pi_\ell U,\pi_\ell V$ are
independent on the interval. In this moving basis the two
coefficient rows of $Z,Z'$ are
\[
 (a,b),\qquad (a'-kc_0,b'-kd_0).
\]
Their determinant is $D_\ell$. Since the first row never vanishes,
$Z\ne0$ and $Z'=\lambda(t)Z$ with
$\lambda=Z'\cdot Z/|Z|^2$. Hence $Z/|Z|$ is constant, say
$W_*=(W,e,f)\in\ell^\perp$. Consequently
\[
 \Xi(t,a(t),b(t))=(\ell\cdot\Xi)\ell+|Z(t)|W_*
\]
is a nonzero common vector of the fixed plane
$\operatorname{span}(\ell,W_*)$ and $\operatorname{span}(U(t),V(t))$.
The map $(X,c,d)\mapsto X+c v'-d v$ has the latter plane as
kernel. Its restriction to the fixed plane has dependent columns,
so
\begin{equation}\label{cv:plane}
 0=[Y+c_0v'-d_0v,W+ev'-fv]=C_*+[Q,v']+[P_*,v],
\end{equation}
where $C_*=[Y,W]+c_0 f-d_0 e$, $Q=eY-c_0W$ and $P_*=d_0W-fY$.

The three coefficients cannot all vanish. If the last two coordinates
of the two spanning vectors have rank two, $Q=P_*=0$ forces
$Y=W=0$ and then $C_*\ne0$. In rank one, change the basis of the
plane so that $e=f=0$. This multiplies the coefficients by a common
nonzero factor, and $Q=P_*=0$ would now give $W=0$. In rank zero
we have $[Y,W]\ne0$.

Analytic continuation gives \eqref{cv:plane} on the whole curve.
Since the curve lies in no line, $Q\ne0$. Put $z=[Q,v]$ and
$w=[P_*,v]$. Then
\[
 z'+w=-C_*,\qquad z''=-kz,\qquad w''=-kw.
\]
Differentiating the first equation twice gives $k'z=C_*k$.
The line through $0$ in the direction $Q$ meets $\Sigma$, so $z$
vanishes somewhere. Thus $C_*=0$. The zeros of $z$ are isolated,
whence $k$ is constant. Solving \eqref{cv:ode} gives
\[
 v(t)=v(0)\cos(\sqrt k\,t)+k^{-1/2}v'(0)\sin(\sqrt k\,t).
\]
Conversely, write a centred ellipse as $v=M(\cos\theta,\sin\theta)$
with $\det M>0$. Then $\dd t=(\det M)\dd\theta$, so
$k=(\det M)^{-2}$ is constant.
Expanding \eqref{cv:D} gives
\begin{equation}\label{cv:expand}
 D_\ell=k(d_0^2-[Y,v']^2)+k^2(c_0^2-[Y,v]^2)
             -k'([Y,v']-d_0)([Y,v]-c_0).
\end{equation}
For constant $k$, the quantity $[Y,v']^2+k[Y,v]^2$ is constant as
well. Take $Y\ne0$, $c_0=0$ and $d_0^2$ equal to this quantity,
then normalize $\ell$. This gives $D_\ell\equiv0$.
\end{proof}

For the unit circle \eqref{cv:expand} reads
$D_\ell=c_0^2+d_0^2-|Y|^2$. To quantify the opposite case we use
the following elementary fact.

\begin{intervallemma}
Suppose $g$ is real valued and $C^j$ on an interval $I$, with
$j\ge1$ and $\inf_I |g^{(j)}|\ge b>0$. Then
\[
 |\{t\in I:|g(t)|\le\eta\}|\le C_j(\eta/b)^{1/j}.
\]
\end{intervallemma}
\begin{proof}
If the set has positive length $a$, choose $j+1$ of its points
$t_0,\ldots,t_j$ separated by at least $a/(4j+4)$, by successive
deletion. Subtracting the interpolating polynomial and applying
Rolle's theorem $j$ times gives some $\xi$ between the points with
\[
 \frac b{j!}\le\frac{|g^{(j)}(\xi)|}{j!}
 =\left|\sum_{i=0}^j\frac{g(t_i)}
                  {\prod_{k\ne i}(t_i-t_k)}\right|
 \le (j+1)\eta\left(\frac{4j+4}{a}\right)^j .
\]
This proves the bound.
\end{proof}

For every real analytic curve outside the exceptional class there
are $\alpha,C>0$ such that
\begin{equation}\label{cv:sub}
 \sup_{|\ell|=1}|\{t:|D_\ell(t)|\le\eta\}|
                   \le C\eta^\alpha,\qquad 0<\eta<1.
\end{equation}
In fact, if every $t$ derivative vanished at a pair $(\ell,t)$,
analyticity and connectedness would give $D_\ell\equiv0$, contrary
to Lemma~\ref{cv:exception}. By continuity each pair has a product
neighbourhood $V_i\times I_i$ on which a particular derivative
of order $j_i\ge0$ has modulus at least $b_i>0$. Use a finite
subcover of $S^3\times(\R/P\mathbb Z)$, lifting the intervals if
necessary. Put $m_0=\max(1,\max_i j_i)$ and
$b=\min(1,\min_i b_i)>0$. In particular
\[
 \inf_{\ell,t}\max_{0\le j\le m_0}|\partial_t^j D_\ell(t)|\ge b .
\]
For any fixed $\ell$, the intervals with $\ell\in V_i$ cover the
period. When $\eta<b$, order-zero intervals contribute nothing.
On the others the interval lemma gives at most
$C_{m_0}(\eta/b)^{1/m_0}$ per interval. Summing the fixed number
of intervals, and using the period length when $\eta\ge b$, proves
\eqref{cv:sub} with $\alpha=1/m_0$. The same compactness argument
applies to any fixed smooth curve for which the displayed finite-order
condition holds uniformly in $\ell$.

\begin{prop}\label{cv:suff}
Let $\Sigma$ be smooth with positive curvature and enclose the
origin. If \eqref{cv:sub} holds, then $\cM_\Sigma$ is bounded on
$L^p(\HH)$ for $2<p<\infty$.
\end{prop}

We prove Proposition~\ref{cv:suff} in the next few subsections.
Together with Lemma~\ref{cv:exception} and Theorem~\ref{main}, it
gives the sufficiency in Theorem~\ref{curves}.

\subsection{Geometry of the projection}
Work on an interval $I_0$ of length at most $10\eta^{10}$ on which
$|D_\ell|\ge\eta$, for $\eta$ sufficiently small. All constants may
depend on the fixed curve. From \eqref{cv:D} and \eqref{cv:jets}
we obtain
\begin{equation}\label{cv:rank}
 \min\{|(a,b)|,|n|,|Z|\}\gtrsim\eta,\quad
 |Z\wedge Z'|\gtrsim\eta^2,\quad
 |\det_{\ell^\perp}(n,n',n'')|\gtrsim\eta^3.
\end{equation}
To verify this, all derivatives of the functions in \eqref{cv:jets}
through any fixed order are bounded uniformly in the unit vector
$\ell$, and $k$ has a positive lower bound. By \eqref{cv:D},
$|D_\ell|\lesssim|(a,b)|$, while $|n|\sim|(a,b)|$ by
\eqref{cv:normal}. Since $|n''\cdot Z|\gtrsim\eta$ we have
$|Z|\gtrsim\eta$. Write $\Pi_{v^\perp}$ for projection perpendicular
to $v$ inside $\ell^\perp$. The identities \eqref{cv:jets} give
\[
 |\Pi_{Z^\perp}Z'|\ge\frac{|n'\cdot Z'|}{|n'|}\gtrsim\eta,\qquad
 |\Pi_{n^\perp}n'|\ge\frac{|n'\cdot Z'|}{|Z'|}\gtrsim\eta .
\]
This gives the wedge bound. Also $Z$ spans the orthogonal complement
of $n,n'$ in $\ell^\perp$. Consequently
\[
 |\det_{\ell^\perp}(n,n',n'')|
    =|n|\,|\Pi_{n^\perp}n'|\,\frac{|n''\cdot Z|}{|Z|}
    \gtrsim\eta^3 .
\]
For $\widehat Z=Z/|Z|$ we have
$|\widehat Z'|=|\Pi_{Z^\perp}Z'|/|Z|\gtrsim\eta$ and
$|\widehat Z''|\lesssim\eta^{-2}$ by differentiation.
On $I_0$ the derivative varies by $O(\eta^8)$. Its component along
the initial unit tangent is thus bounded below by $c\eta$.
Integrating gives the difference estimate below. The sum has norm
at least one because $|\widehat Z'|\lesssim\eta^{-1}$ and
$|I_0|\le10\eta^{10}$. Hence
\begin{equation}\label{cv:sep}
 \min_\pm|\widehat Z(t)\pm\widehat Z(t')|
                           \gtrsim\eta |t-t'|,\qquad t,t'\in I_0.
\end{equation}
For $t_1,t_2,t_3\in I_0$ we also have
\begin{equation}\label{cv:triple}
 |\det_{\ell^\perp}(n(t_1),n(t_2),n(t_3))|
                \gtrsim\eta^3\prod_{i<j}|t_i-t_j|.
\end{equation}
For distinct arguments set $n[i,j]=(n(t_j)-n(t_i))/(t_j-t_i)$,
$n[1,2,3]=(n[2,3]-n[1,2])/(t_3-t_1)$. Column operations give
\[
 \frac{\det(n(t_1),n(t_2),n(t_3))}
      {\prod_{i<j}(t_j-t_i)}
  =\det(n(t_1),n[1,2],n[1,2,3]).
\]
By the mean value formula for divided differences, applied to
each component, the last two columns are
$n'(t_1)+O(|I_0|)$ and $n''(t_1)/2+O(|I_0|)$.
The error is uniform even when two points are arbitrarily close,
since the third derivatives are uniformly bounded. The determinant
error is $O(\eta^{10})$, less than half the lower bound from
\eqref{cv:rank} for the leading determinant when $\eta$ is small.
This proves \eqref{cv:triple}. Repeated arguments give zero on
both sides. Dividing each column by its norm preserves the lower
bound up to a fixed constant, since $|n|\lesssim1$.

Now take $(a_*,b_*)$ in the fixed annulus and suppose that
$|N(t,a_*,b_*)\cdot\ell|\lesssim\Delta$ with $\Delta\ll\eta^2$.
By \eqref{cv:normal} its distance to $\R(A,-kB)$ equals
$|b_* A+ka_*B|/(A^2+k^2B^2)^{1/2}\lesssim\Delta/\eta$.
The nearest point $h(A,-kB)$ has length comparable to one, so
$c\le |h|\le C/\eta$ by \eqref{cv:rank}. Since \eqref{cv:cone}
is linear in the last two variables with bounded coefficients,
$\pi_\ell\Xi(t,a_*,b_*)$ lies within $C\Delta/\eta$ of the cone
\begin{equation}\label{cv:project}
 \mathcal S_\ell=\{h Z(t):t\in I_0,\ c\le |h|\le C/\eta\}
                       \subset\ell^\perp
\end{equation}
at the same $t$. Its normal is $n(t)$. In particular the projected
frequency has length at least $c'\eta$.

We will use graph coordinates on \eqref{cv:project}. By
\eqref{cv:rank} some two-row minor of $(Z,hZ')$ has modulus at
least $c\eta^2$. All fixed positive orders of differentiation of
the parametrization cost $O(\eta^{-1})$. The selected square
differential thus has smallest singular value at least $c\eta^3$.
Use parameter squares of side $\eta^{42}$ with a margin of four
side lengths. Throughout each enlarged square the change of the
differential is $O(\eta^{41})$. The line segment argument of
Lemma~\ref{inverse:volume} gives an inverse Lipschitz constant
$C\eta^{-3}$. By the inverse function theorem and the distance
to the boundary, the projected image has a margin $c\eta^{45}$
around the image of the inner square. Differentiating the inverse
identity successively through order $512$ costs only fixed powers
of $\eta^{-1}$, since each step solves with this same differential.
There are $O(\eta^{-85})$ squares. Thus the graph bounds and
their domain margins in Proposition~\ref{bct} hold with
$D=C\eta^{-C}$, after further subdivision if necessary.
For three arcs separated by $\eta^{20}$ these enlargements preserve
at least half the separation and $|D_\ell|\ge\eta/2$. The proof
of \eqref{cv:triple} on the slightly enlarged interval still gives
a lower bound $c\eta^{63}$ for the determinant of the unit normals.

\subsection{Restriction to a neighbourhood of a hypersurface}
We record the consequence of \eqref{mult} needed at both scales.
For $n=3,4$ let $B_S$ be a cube of side $S\ge2$ in $\R^n$.
Suppose that $\widehat G_j$ is supported within $S^{-1+1/100}$
of the $j$th of $n$ graphs satisfying Proposition~\ref{bct} with
parameter $D$. Assume that the same bounds hold at the vertical
projections of the Fourier supports. For each frequency in the support,
assume that its vertical projection and a graph point within
$S^{-1+1/100}$ of the frequency lie in a common extended chart
whose slope bound holds along the segment joining their base points.
Then
\begin{equation}\label{cv:thick}
 \int_{B_S}\prod_{j=1}^n|G_j|^{q_n}
 \lesssim D^C S^{-n/(n-1)+1/20}
                \prod_{j=1}^n\|G_j\|_2^{2/(n-1)},
 \qquad q_n=\frac{2}{n-1}.
\end{equation}
The same bound holds for unions of at most $D^C$ such patches per
factor, with a change in the exponent of $D$, provided every choice
of patches has the stated transversality. One assigns each frequency
to a single patch and uses $q_n\le1$.

In orthonormal coordinates for graph $j$, write frequencies as
$(\xi',p_j(\xi')+k/S+a)$ with $0\le a<1/S$.
The slope bound gives $O(D^C S^{1/100})$ possible $k$ on each
patch, using the graph extension. Translate $B_S$ to the origin,
absorbing the resulting modulation in the Fourier data $g_j$.
Expansion of the vertical exponential gives, for exponent $m$,
the density
\[
 u_{j,k,m}(\xi')=\int_0^{1/S}(Sa)^m
         g_j(\xi',p_j(\xi')+k/S+a)\dd a .
\]
Its $L^2$ norm is bounded by $S^{-1/2}$ times the norm of $g_j$
on the strip by Cauchy--Schwarz. The remaining factors have modulus
at most $C^m/m!$ on $B_S$. Use subadditivity of the $q_n$ power,
\eqref{mult} with $\epsilon=1/100$, and sum in $m$.
By H\"older, summing the strip norms raised to $q_n$ costs
$(CD^C S^{1/100})^{1-q_n/2}$ per factor relative to the full
norm raised to $q_n$. The $n$ factors contribute $S^{-n/(n-1)}$.
The additional exponent is $1/100$ from restriction plus
$n(1-q_n/2)/100$ from the strips, totalling $1/40$ for $n=3$
and $11/300$ for $n=4$. Both are less than $1/20$.

\subsection{A joint frequency decomposition}
Keep $I,I',\rho$ from Section~\ref{sec:local}. In this section
$F$ denotes a projection of $\rho(2\sqrt q)A_{2\sqrt q}^\Sigma f$,
extended by zero for $q\le0$. We use one inhomogeneous dyadic
partition in $(\tau,\lambda)$, including the directions along the
coordinate axes. For $L\ge2$ the multiplier is
$\chi(\tau/L,\lambda/L)$ with $\chi$ smooth and supported in a fixed
annulus. Since $\dd y=r\dd r\dd t=2\dd q\dd t$ for $y=x+rv(t)$,
\begin{equation}\label{cv:phase}
\begin{split}
 \widehat F_{u,q}(x,\lambda,\tau)
 &=\tfrac12\chi(\tau/L,\lambda/L)
   \int_{\R^2} e^{i\lambda\om(x,y)-i\tau g(y-x)}
            M(y-x)\widehat f_u(y,\lambda)\dd y,\\
 M(y)&=\rho(j(y))m(t(y)).
\end{split}
\end{equation}
Let $F_{\psi,\varpi}$ denote the result of inserting cutoffs
$\psi(t(y-x))$ and $\varpi(\arg(\tau+i\lambda))$ in \eqref{cv:phase}.
For an arc cutoff $\psi$ of width $w\le1$ we have
\begin{equation}\label{cv:basic}
 \|F_{\psi,\varpi}\|_\infty\lesssim w\|f\|_\infty,\qquad
 \|F_{\psi,\varpi}\|_2^2\lesssim w^{-C}L^{-1}\|f\|_2^2.
\end{equation}
Either cutoff may be omitted, taking $w=1$ when $\psi$ is absent.
The bounds are uniform in the width of $\varpi$.

For the first bound, $\psi$ restricts the original average to an
arc of length $O(w)$. The kernel of the remaining multiplier in
$u,q$ has uniformly bounded $L^1$ norm. After rotation and dilation
along the two axes of the sector, the symbol has uniformly bounded
derivatives on a fixed compact set.
For the second bound, the mixed Hessian of the phase divided by $L$
has determinant
\[
 a^2\det D^2g(y-x)+b^2/4\gtrsim1.
\]
Partition $y-x$ into finitely many small balls. At fixed frequencies
on one such ball, the $y$-gradient of the phase difference in the
horizontal $TT^*$ kernel has length at least $cL|x-x'|$, by averaging
the mixed Hessian along the segment. Higher $y$-derivatives of the
difference are $O_j(L|x-x'|)$. Integration by parts bounds the kernel
by $Cw^{-C}(1+L|x-x'|)^{-4}$. Schur's test gives a squared norm of
order $w^{-C}L^{-2}$. Integrate over an interval of length $O(L)$
in $\tau$ and use Plancherel in $\lambda$.

For any fixed bounded box $\Omega\subset\HH$ we claim that for
some $\delta>0$,
\begin{equation}\label{cv:fourth}
 \int_{\Omega\times I'}|F|^4\lesssim L^{-1-\delta}|E|,
 \qquad |f|\le\ind_E,\quad |E|\le1.
\end{equation}
By inversion in \eqref{cv:phase}, $\|F\|_\infty\lesssim L^2|E|$,
so \eqref{cv:basic} suffices for $|E|<L^{-3}$. If the claim fails,
there is a sequence $L\to\infty$ with $L^{-3}\le|E|\le1$ along which
the left side is at least $L^{-1-o(1)}|E|$. By \eqref{cv:basic}
we can find $0<\beta=L^{-o(1)}\le1$ such that
\begin{equation}\label{cv:large}
 \cE=\{P\in\Omega\times I':|F(P)|\ge\beta\},\qquad
 |\cE|\ge L^{-1-o(1)}|E|.
\end{equation}
Indeed, take $\beta^2$ to be half the ratio of the local fourth
moment to the global second moment, capped at one. In the remainder of this section
all $o(1)$ terms refer to this new sequence, with the convention
on uniformity used after \eqref{basic}.

\subsection{Localization at two scales}
Set
\begin{equation}\label{cv:scales}
 R=L^{1/20},\qquad T=L^\kappa,\qquad \Delta=T^{-1},\qquad
 \eta=T^{-\sigma},\qquad w=\eta^{30}.
\end{equation}
We choose $\sigma$ small first and then $\kappa$ small, both less
than $1/1000$. Partition $t$ into arcs of width $w$, with pieces
$F_\nu$. Refine each piece by partitions of mesh $T^{-8}$ in $t$
and $\arg(\tau+i\lambda)$, obtaining $F_i$ with parent $\nu(i)$.
There are $O(T^{16})$ pieces in all. For each fine $t$ interval we
use the full partition in the frequency angle, so summation in that
angle restores an average cut off only in $t$. The cutoffs at each mesh
are translates of rescaled fixed smooth bumps with centres
uniformly spaced up to rounding the number of intervals.

Tile the region of integration by cubes of side $R/L$ in the
coordinates $P=(x,u,q)$. For each centre $P_0=(x_0,u_0,q_0)$ set
$r_0=2\sqrt{q_0}$ and use the coordinates
\[
 \mathsf B(\zeta,\lambda,\tau)=
  \big(-J(2\zeta-\lambda Jx_0)/r_0,\tau,\lambda\big),
 \qquad s=L(\mathsf B^{-1})^\trans(P-P_0).
\]
The norms of $\mathsf B$ and its inverse are bounded uniformly.
A bounded number of $R$-cubes in $s$ cover the image of the original
cube. Subdivide these into $T$-cubes, keeping the same coordinates
and allowing full cubes at the boundary. Fixed enlargements have
bounded overlap at each scale, and $\dd P\sim L^{-4}\dd s$.
As in the proof of \eqref{generation:rec}, when measuring sets
we intersect each half-open cell with its coarser cells and the
original region. All cutoffs and activity tests use the full cubes.
The family of $3Q$ has bounded overlap since $T=o(R)$ and the
coordinate maps and their inverses have bounded distortion.

For $S=R,T$ let $W_S$ be a cutoff of the corresponding cube, supported
in a fixed dilate. In the $s$ variables the Fourier transform of
$W_S F_i$ is concentrated within
\begin{equation}\label{cv:width}
 C S^{-1+1/200}
\end{equation}
of the portion of \eqref{cv:cone} specified by the cutoffs. Outside
this neighbourhood its $L^1$ and $L^2$ norms, with any fixed
polynomial weight in frequency, are $\negl$ for every $J$. The
assertion holds for $F$, for $F_\nu$ and with an additional $t$
cutoff of width $R^{-1/4}$.

In the kernel proof of \eqref{loc:kernel} replace the phase by
$L\{\alpha(q-g(y-x))+\beta_1(u+\om(x,y)-v)\}$, where
$(\alpha,\beta_1)=(\tau,\lambda)/L$. On
$|q_0-g(y-x_0)|>CL^{-1/2}$ each integration in $\alpha$ gains
$O(T^8 L^{-1/2})$, since $R/L\ll L^{-1/2}$ and only the frequency
angle cutoff costs $T^8$. On the complement the $s$-gradient
differs from $\Xi(t(y-x),\alpha,\beta_1)$ by $O(L^{-1/2})$.
In $s=s_0+S z$ the phase derivatives of order $j\ge2$ are
$O_j(S^j L^{1-j})$, and amplitude derivatives are bounded since
$S(T^8+R^{1/4})/L\ll1$. Off \eqref{cv:width} the gradient of
the difference phase in $z$ has length at least $cS^{1/200}$ and
at least $cS|\xi|$ for large $|\xi|$. For any fixed $\nu,m$ the
kernel differentiated $\nu$ times in $\xi$ is therefore bounded by
\[
 C_{\nu,m,N} L^{C_{\nu,m}}(1+|\xi|)^{-m}
     \big[(T^8 L^{-1/2})^N+S^{-N/200}\big]
\]
after additional integrations for the weight. This proves the
weighted tail bounds for $S=T,R$. The order $N$ may depend on
$\kappa$ and the requested decay. The total number of cells and
pieces is polynomial in $L$.

On an $R$-cube $B$ take $W_R=1$ on $4B$. Bernstein's inequality
on a fixed frequency ball and \eqref{cv:basic} give
$|\nabla_s F|+|\nabla_s F_i|\lesssim1$ on $3B$. Also
\begin{equation}\label{cv:mass}
 e_i=\int |W_R F_i|^2\dd s\lesssim R^{4-1/4}.
\end{equation}
Indeed, split $t$ further into arcs of length $R^{-1/4}$. Each
piece has supremum norm $O(R^{-1/4})$ by the arc length bound.
The corresponding frequency neighbourhoods have bounded overlap.
The last two coordinates of $\Xi$ recover $a,b$, and the horizontal
component of $\Xi_t$ has length bounded below on the annulus.
Thus on finitely many fixed parameter patches the parametrization
has a Lipschitz inverse. Since \eqref{cv:width} at $S=R$ is much
smaller than $R^{-1/4}$, Plancherel gives \eqref{cv:mass}.

\subsection{Four independent normals}
Call $i$ active on a $T$-cube $Q$ if $\sup_{2Q}|F_i|>T^{-100}$.
Choose a representative unit normal $N_i$ to \eqref{cv:cone} on
each fine piece. Its variation there is $O(T^{-8})$. Call $Q$
transverse if four active indices satisfy
\[
 |\det(N_{i_1},N_{i_2},N_{i_3},N_{i_4})|\ge\Delta^4 .
\]
For a fixed such quadruple apply \eqref{cv:thick} in dimension four
on the $R$-cube $B$, allowing independent translations $|v_j|\le20T$.
The cone is regular on the annulus. On each piece use a bounded
number of graph charts and extend them slightly. The normal errors
are $O(T^{-8}+R^{-1+1/200})\ll T^{-4}$, so we can take $D=CT^C$.
Translation of $W_R F_i$ preserves its frequency support and norm.
We obtain
\begin{equation}\label{cv:fourtrans}
 \int_B\prod_{j=1}^4|F_{i_j}(s+v_j)|^{2/3}\dd s
 \lesssim T^C R^{-4/3+1/20}\prod_{j=1}^4 e_{i_j}^{1/3}+\negl .
\end{equation}
Here and below we may enlarge $B$ by a fixed factor to accommodate
boundary cubes.

Each active piece exceeds $T^{-100}/2$ in modulus on a ball of
radius $cT^{-100}$ in $3Q$, by the gradient bound. For every $s\in Q$
average independently over $v_j$ in the ball of radius $20T$.
The expected product on the left of \eqref{cv:fourtrans} is at
least $cT^{-C}$. Integrate over the cubes for this quadruple and
sum over $O(T^{64})$ quadruples. By \eqref{cv:mass},
\[
 \prod_{j=1}^4 e_{i_j}^{1/3}\le(\max_i e_i)^{1/3}\sum_i e_i,
 \qquad -\tfrac43+\tfrac1{20}+\tfrac{4-1/4}{3}=-\tfrac1{30}.
\]
The resulting volume bound in $s$ is $CT^C R^{-1/30}\sum_i e_i$
up to negligible errors. Returning to $P$, using bounded overlap
and summing \eqref{cv:basic} over the fine pieces gives
\begin{equation}\label{cv:transvol}
 \left|\cE\cap\bigcup_{Q\ \mathrm{transverse}}Q\right|
 \lesssim T^{C_4}R^{-1/30}L^{-1}|E|+\negl .
\end{equation}
The exponent $C_4$ is independent of $\kappa$.

\subsection{Three arcs on a slice}
On each remaining $Q$ all active unit normals lie within $C\Delta$
of a single hyperplane $\ell^\perp$, where $|\ell|=1$. Indeed,
choose normals successively at maximal distance from the span of
those already chosen. If four successive distances exceed $\Delta$,
their product contradicts the determinant bound. Extend the span
at the first failure to a hyperplane if necessary. On every active
piece we then have
\[
 |N(t,a_*,b_*)\cdot\ell|\lesssim\Delta
\]
throughout its portion of the annulus. The vector $\ell$ is fixed
on $Q$.

Discard every whole arc of width $w$ meeting $\{|D_\ell|<2\eta\}$.
Their union lies in $\{|D_\ell|<3\eta\}$ since $D_\ell'$ is bounded.
By \eqref{cv:sub}, bounded overlap and the arc length estimate, the
discarded sum has supremum norm $O(\eta^\alpha)$. At a point of
$\cE\cap Q$ the remaining terms with $|F_\nu|<w^2$ contribute
$O(w)$ in all. Since $\eta^\alpha+w=o(\beta)$ and
$\|F_\nu\|_\infty\lesssim w$, at least $c\beta/w$ arcs survive
with $|F_\nu|\ge w^2$.

Group their centres into intervals of length $\eta^{10}$. Some
interval contains at least $c\beta\eta^{10}/w$ such centres.
This exceeds any fixed multiple of $\eta^{20}/w$ for large $L$.
We can therefore select three centres separated by at least
$3\eta^{20}$. The three arcs lie in an interval $I_0$ of length
at most $10\eta^{10}$ with $|D_\ell|\ge\eta$, again by the bound
on $D_\ell'$. They remain separated by $\eta^{20}$ after a small
enlargement.

Take $W_Q$ equal to one on $Q$ and supported in $2Q$, and put
\[
 G_\nu=W_Q\sum_{\substack{\nu(i)=\nu\\ i\ \mathrm{active}}}F_i .
\]
Omitting at most $CT^{16}$ inactive terms gives
\begin{equation}\label{cv:inactive}
 |G_\nu-W_QF_\nu|\lesssim T^{-84}.
\end{equation}
Let $\mathcal T_Q$ consist of all triples of retained arcs
separated by at least $\eta^{20}$ in a common interval $I_0$ of
length at most $10\eta^{10}$ on which $|D_\ell|\ge\eta$.
Here an arc is retained if it misses $\{|D_\ell|<2\eta\}$,
independently of the values of $F_\nu$. Thus $\mathcal T_Q$ is
fixed for $Q$. For each point of $\cE\cap Q$ a triple selected
above belongs to this family, and on it all three $|G_\nu|$ are
at least $w^2/2$ since $T^{-84}=o(w^2)$. Consequently
\begin{equation}\label{cv:select}
 w^6\ind_{\cE\cap Q}(s)
 \le8\sum_{(\nu_1,\nu_2,\nu_3)\in\mathcal T_Q}
       |G_{\nu_1}(s)G_{\nu_2}(s)G_{\nu_3}(s)|,\qquad
 \#\mathcal T_Q\lesssim w^{-3}.
\end{equation}

Write $s=s'+z\ell$, $s'\in\ell^\perp$, and
$H_z(s')=H(s'+z\ell)$. For $\xi'\in\ell^\perp$,
\[
 \widehat{H_z}(\xi')=(2\pi)^{-1}\int e^{iz\rho}
                      \widehat H(\xi'+\rho\ell)\dd\rho .
\]
In particular the compact frequency part projects into the
orthogonal projection of its support. If $H$ is the inverse
transform of a discarded tail, then
\[
 \sup_z\|\widehat{H_z}\|_1\lesssim\|\widehat H\|_1,\qquad
 \sup_z\|\widehat{H_z}\|_2^2
 \lesssim\int_{\R^4}(1+|\xi|^2)|\widehat H(\xi)|^2\dd\xi .
\]
The second inequality follows by inserting the weight
$(1+\rho^2)^{-1}$ in Cauchy--Schwarz. Both bounds are negligible
uniformly in $\ell$ even after summing all pieces in $Q$.

For an arc of an admissible triple, \eqref{cv:project} shows that
its active slice frequencies lie within
\[
 C(T^{-1+1/200}+\Delta/\eta)\le T^{-1+1/100}
\]
of the appropriate part of $\mathcal S_\ell$, up to these tails.
The thickness is $o(\eta^{45})$ for $\sigma<1/1000$, so vertical
projection stays inside the enlarged charts. Their unit normals
have determinant at least $c\eta^{63}$. Thus all hypotheses of
\eqref{cv:thick} hold with $D=C\eta^{-C}$ uniformly in $z$.

For each selected arc we claim
\begin{equation}\label{cv:slice}
 E_\nu(z)=\int_{\ell^\perp}|G_\nu(s'+z\ell)|^2\dd s'
                  \lesssim T^{3-1/4}.
\end{equation}
Partition the fine $t$ indices according to intervals $J$ of
length $T^{-1/4}$ containing their centres. Let $H_J$ be the
portion of $G_\nu$ in this block, including $W_Q$. There are at
most $CT^{1/4}$ blocks. On $2Q$ restore the inactive terms in
the block for the purpose of estimating its size. This changes it
by at most $CT^{16}T^{-100}$. With all frequency angles restored
their partition sums to one. The remaining cutoff is bounded by
one and supported in an enlargement of $J$ by $O(T^{-8})$. The
first estimate in \eqref{cv:basic}, which only uses the length of
the arc and the supremum of its cutoff, gives
\[
 \|H_J\|_\infty\lesssim T^{-1/4}+T^{-84}\lesssim T^{-1/4},\qquad
 \|(H_J)_z\|_2^2\lesssim T^3T^{-1/2}.
\]
For the second inequality the slice of $\supp W_Q\subset2Q$
has three-dimensional volume at most $CT^3$.

For frequency overlap use the active terms alone. Discard the
Fourier tails of each block as above, writing the remaining
function as $H_J^0$. The model frequencies $hZ(t)$ have length
at least $c\eta$. For unit vectors $u,v$ and positive $a,b$ the
identity $|au-bv|^2=(a-b)^2+ab|u-v|^2$, applied with either
sign, gives by \eqref{cv:sep} a separation of at least
$c\eta^2|t-t'|$. Hence two blocks more than a fixed number of
intervals apart have disjoint thickened projections, since
$\eta^2T^{-1/4}\gg T^{-1+1/100}$. This gives bounded overlap on
every slice. Plancherel in the slice variables now gives
\begin{align*}
 E_\nu(z)&\lesssim\sum_J\|(H_J^0)_z\|_2^2+\negl\\
 &\lesssim\sum_J\|(H_J)_z\|_2^2+\negl
 \lesssim T^{1/4}T^3T^{-1/2}=T^{3-1/4}.
\end{align*}
The physical support estimate is used before cutting off the
Fourier tails. No support assertion for $H_J^0$ is needed.

For each admissible triple use \eqref{cv:thick} in dimension three
on the slice $Q_z=\{s':s'+z\ell\in Q\}$, contained in a cube of
side $CT$. By \eqref{cv:slice},
\begin{align*}
 \int_{Q_z}\prod_{j=1}^3|G_{\nu_j}(s'+z\ell)|\dd s'
 &\lesssim \eta^{-C} T^{-3/2+1/20}
                         \prod_{j=1}^3 E_{\nu_j}(z)^{1/2}+\negl\\
 &\lesssim \eta^{-C} T^{-3/40}
                         \sum_{j=1}^3 E_{\nu_j}(z)+\negl .
\end{align*}
Here $-3/2+1/20+(3-1/4)/2=-3/40$. The error from a Fourier tail
is negligible by the uniform slice bounds, Cauchy--Schwarz for
two factors and the supremum bound for the third. Integrate over
the $z$ interval meeting $Q$, of length $O(T)$, and use
$\int E_\nu(z)\dd z=\|G_\nu\|_2^2$. By \eqref{cv:select},
\begin{align*}
 |\cE\cap Q|_s
 &\lesssim w^{-6}\eta^{-C}T^{-3/40}
      \sum_{(\nu_1,\nu_2,\nu_3)\in\mathcal T_Q}
                    \sum_{i=1}^3\|G_{\nu_i}\|_2^2+\negl\\
 &\lesssim w^{-9}\eta^{-C}T^{-3/40}
                      \sum_\nu\|G_\nu\|_2^2+\negl .
\end{align*}
The factor $w^{-9}=\eta^{-270}$ costs only a fixed power.

It remains to sum the errors in \eqref{cv:inactive}. Restrict to
cubes meeting $\cE$. For each such cube the gradient bound gives a
ball of radius $c\beta$ in $3Q$ on which $|F|\ge\beta/2$.
Consequently $\int_{3Q}|F|^2\dd s\gtrsim\beta^6$. Squaring
\eqref{cv:inactive} on $2Q$ and summing in $\nu$ gives
\begin{align*}
 \sum_\nu\|G_\nu\|_2^2
 &\lesssim\sum_\nu\int_{2Q}|F_\nu|^2\dd s+w^{-1}T^4T^{-168}\\
 &\lesssim\sum_\nu\int_{2Q}|F_\nu|^2\dd s+
       w^{-1}T^{-164}\beta^{-6}\int_{3Q}|F|^2\dd s .
\end{align*}
Here $w^{-1}T^{-164}\beta^{-6}=T^{-164+30\sigma+o(1)}\le1$,
since $\kappa$ is fixed. Multiplying each bound by the Jacobian
$\sim L^{-4}$ and summing with bounded overlap now costs at most
\[
 C\eta^{-C}T^{-3/40}
   \left(\sum_\nu\|F_\nu\|_{L^2_P}^2+\|F\|_{L^2_P}^2\right)+\negl .
\]
By \eqref{cv:basic} the parentheses are bounded by
$Cw^{-1-C}L^{-1}|E|$. This proves
\begin{equation}\label{cv:othervol}
 \left|\cE\cap\bigcup_{Q\ \mathrm{nontransverse}} Q\right|
 \lesssim\eta^{-C_3}T^{-3/40}L^{-1}|E|+\negl .
\end{equation}

All the polynomial losses here involve fixed derivative orders and
fixed powers in the graph estimates and in \eqref{cv:thick}. We can
choose $\sigma$ small enough for the chart enlargements above and
$\sigma C_3<3/80$, then $\kappa$ small enough that
$\kappa C_4<1/1200$. With the scales in \eqref{cv:scales}, the
factors in \eqref{cv:transvol} and \eqref{cv:othervol} satisfy
\[
 T^{C_4}R^{-1/30}\le L^{-1/1200},\qquad
 \eta^{-C_3}T^{-3/40}\le L^{-3\kappa/80}.
\]
Since $|E|\ge L^{-3}$, this contradicts \eqref{cv:large} and proves
\eqref{cv:fourth}.

\subsection{Completion of the maximal estimate}
Let $T_L f=\sup_{q\in I}|F(\cdot,q)|$. Reproduction in $q$ at
frequency $L$, as in Section~\ref{sec:global}, costs a factor $CL$
in the fourth or second moment. For the fourth moment the tail
from outside $I'$ is $O_J(L^{-J})|E|$ by \eqref{cv:basic}.
Consequently
\[
 \int_\Omega |T_L f|^4\lesssim L^{-\delta}|E|
            \quad (|f|\le\ind_E,\ |E|\le1),\qquad
 \|T_L f\|_2\lesssim\|f\|_2 .
\]
We also have the uniform $L^\infty$ bound. The level set argument
following \eqref{restricted} therefore gives local strong bounds
with a power saving for every $2<p<\infty$.

For clarity, the group kernel in \eqref{cv:phase} at time $q$,
acting by integration of $f(X(y,u))$, is
\[
 K_{L,q}(y,u)=\tfrac12 M(y)L^2
                   \check\chi\big(L(q-g(y)),-Lu\big).
\]
It has fixed compact horizontal support. For a large central tile
offset $a$ the kernel is bounded by $C_N L^2(1+L|a|)^{-N}$.
The preceding level set argument gives \eqref{tile:local} for
$T_L$ with $\gamma_p=\delta(p_0-2)/(2p)$. In \eqref{tile:sum}
the same finite set of horizontal offsets, enlarged to contain
$\supp M$, suffices. The large-offset estimate is bounded by
$C_N L^2(1+|a|)^{-N}$, so choosing $\theta,N$ there gives
$\|T_L f\|_p\lesssim_p L^{-b_p}\|f\|_p$ for some $b_p>0$.
For $L=1$ the low pass symbol yields the stated kernel formula
with $L=1$ and a Schwartz factor, giving the uniform bound directly.

For $s=2^\ell$ and $s\le r\le2s$ we again have
$|A_r^\Sigma S_s f|\lesssim\cH f$ by the support and size of the
kernel. In \eqref{reconstruct} replace the product partition by
the joint partition in \eqref{cv:phase}, including its low pass.
The cut-off curve average of a smooth compactly supported function
is smooth and compactly supported in $u,q$, locally uniformly in
$x$, so inversion again gives absolute local uniform convergence
before taking any finite collection of radius intervals.
At each $L$ apply \eqref{split}. Both first derivatives of the
Schwartz factor and derivatives of $M,g$ on the horizontal support
give $|\nabla K_{L,q}|\le C_N L^3(1+|u|)^{-N}$. Inserting this
kernel into \eqref{right:diff} yields the bound
$CL^{-2}\cH f$ in \eqref{veryhigh}. For the second term,
\eqref{diff} and the dilates of the $T_L$ estimate give a norm
bound $C_p J_L L^{-b_p}\|f\|_p$. There is only one joint band per
dyadic $L$, so $\sum_L(L^{-2}+J_L L^{-b_p})<\infty$.
Monotone convergence in the radius intervals and the representative
argument of Section~\ref{sec:global} with $\mu_\Sigma$ in place of
$\sigma$ finish the proof, including the immediate $L^\infty$
bound. This proves Proposition~\ref{cv:suff} and
Theorem~\ref{curves}.\hfill$\square$

\subsection{Circles with moving centres}
For $\Sigma=c+S^1$, $0<|c|<1$, the horizontal centres of the
dilates are $rc$. In this case we can quantify \eqref{cv:sub}
and obtain a neighbourhood of smooth examples.

\begin{cor}\label{perturb}
Fix a circle enclosing the origin whose centre is different from
the origin. Every smooth curve sufficiently close to this circle
in $C^9$ satisfies the conclusion of Theorem~\ref{curves}.
\end{cor}
\begin{proof}
After rotation and dilation write $v=(a_0+\cos\theta,\sin\theta)$
with $0<a_0<1$. Set $p_0=1+a_0\cos\theta$, $H=[Y,\partial_\theta v]$
and $Q=[Y,v]$. Then $\dd t=p_0\dd\theta$, $k=p_0^{-3}$ and
$k'=3a_0\sin\theta\,p_0^{-5}$. By \eqref{cv:expand},
\[
 p_0^6D_\ell=d_0^2p_0^3-p_0H^2+c_0^2-Q^2
       -3a_0\sin\theta\,(H-d_0p_0)(Q-c_0).
\]
This is a trigonometric polynomial of degree at most three.
Lemma~\ref{cv:exception} excludes the zero polynomial. Multiplication
by $e^{3i\theta}$ gives a polynomial in $e^{i\theta}$ of degree at
most six, so every zero has order at most six. By compactness,
\[
 \inf_{|\ell|=1,t}\max_{0\le j\le6}|\partial_t^j D_\ell(t)|>0 .
\]
For a nearby parametrization $\widetilde v$, the function
$\widetilde p=[\widetilde v,\partial_\theta\widetilde v]$ stays
bounded away from zero since $p_0\ge 1-a_0$. In the parameter $t$
defined by $\dd t=\widetilde p\dd\theta$, $\partial_t=\widetilde p^{-1}\partial_\theta$.
By \eqref{cv:expand}, the value of $\partial_t^jD_\ell$ at each
$\theta$ depends continuously on $\ell$ and on the derivatives of
$\widetilde v$ through order $j+3$. For $0\le j\le6$ this requires
at most nine derivatives. Compactness in $(\ell,\theta)$ therefore
preserves the finite-order condition above under sufficiently small
$C^9$ perturbations. For each such smooth curve the divided difference
argument gives \eqref{cv:sub} with $\alpha=1/6$. The result follows
from Proposition~\ref{cv:suff} and the necessary condition in the
introduction.
\end{proof}

The size of the $C^9$ neighbourhood may depend on the displacement
of the centre. The proof of Proposition~\ref{cv:suff} still uses
the smoothness of each curve, and the operator norm may depend on
derivatives of order higher than nine. We claim no uniform norm
bound over this neighbourhood.

For a general smooth curve even positive curvature does not
guarantee \eqref{cv:sub}. For instance, perturb the
radial function of the unit circle by a small smooth bump supported
in a short arc. The curvature stays positive. On every unchanged
arc, $D_\ell$ vanishes for $c_0^2+d_0^2=|Y|^2$. Thus the sublevel
estimate fails there. The argument leaves open the full class of
smooth curves in horizontal dimension two.

\appendix
\section{A quantitative multilinear estimate}\label{sec:appendix}
We prove Proposition~\ref{bct} for $n=3,4$, with $q_n=2/(n-1)$.
We use the induction on scales of
multilinear restriction theory \cite{BCT} and the elementary
multiscale proof of the multilinear Kakeya inequality in \cite{Guth}.
We keep the normalization of the normals separate from the induction
so that the dependence on $D$ occurs only once.

\subsection{Counting lines}
Fix $\epsilon_1>0$ and $C\ge1$. For $1\le i\le n$ consider a family
of lines in $\R^n$ parametrized by the $i$th coordinate, with slopes
in the other coordinates of modulus at most $\epsilon_2$. Attach a
nonnegative weight $w_\ell$ to each line. If $Q$ is a grid cube of side
$\rho$ in the unit cube, let $n_i(Q)$ be the weight of lines of
family $i$ within distance $C\rho$ of $Q$. For sufficiently small
$\epsilon_2=\epsilon_2(C,\epsilon_1)$,
\begin{equation}\label{tube}
 \sum_Q \prod_{i=1}^n n_i(Q)^{1/(n-1)}
 \lesssim_{\epsilon_1,C}\rho^{-\epsilon_1}
            \prod_{i=1}^n\left(\sum_{\ell\text{ in family }i}
                                          w_\ell\right)^{1/(n-1)}.
\end{equation}

First take $\rho=A^{-m}$ with $A$ a large integer and
$\epsilon_2\le1/(10A)$. At the first subdivision evaluate each line
of family $i$ at $x_i=1/2$ and project that point by $P_i$.
For any child cube counting this line the projected point lies within
$C'/A$ of the projected cube, by the slope bound. Assign the weight
to every projected grid cube within that distance. This bounds
$n_i$ at the first level depending only on the other $n-1$ grid
indices. Each weight is assigned at most $O_C(1)$ times.
Inequality \eqref{lw} therefore gives the first-level bound with
constant $C_0$ independent of $A$.

In each parent keep only lines within $C$ times its side length.
Any line counted by a child is retained. Rescale to the unit cube
and repeat, using the midpoint of the parent's parameter interval.
The total factor is at most $C_0^m$. Choose $A$ so large that
$C_0\le A^{\epsilon_1}$. For intermediate $\rho$ compare with the
next larger grid scale, allowing boundedly many overlaps with
constants depending on $A$. This proves \eqref{tube}.

\subsection{Nearly coordinate normals}
Work first with $\Sigma_i$ defined on $[-2,2]^{n-1}$, with $d\Sigma_i$
within a sufficiently small multiple of $\epsilon_2$ of $P_i^\trans$
and derivatives of orders $2,\ldots,512$ bounded by one. Insert a fixed
smooth amplitude $\vartheta$ supported in $(-1,1)^{n-1}$ and equal to
one on $[-1/2,1/2]^{n-1}$. For this class let $\cB(R)$ be the least
constant bounding
\[
 R^n\int_{[0,1]^n}\prod_{i=1}^n
          |\cE_i(\vartheta u_i)(RX)|^{q_n}\dd X
\]
for $\|u_i\|_2\le1$, $1\le i\le n$. It is finite for bounded $R$.
The amplitude will remain fixed throughout the induction.

Take $\sigma=R^{-1/2}$ and decompose each $u_i$ on parameter cubes
of side $\sigma$. After a smooth partition and Fourier expansion
on slightly larger cubes we may write
\[
 u_i(z)=\sum_{\theta,k}c_{i,\theta,k}\sigma^{-(n-1)/2}
   \vartheta_\theta((z-z_\theta)/\sigma)
          e^{2\pi i k\cdot(z-z_\theta)/(C_1\sigma)},\qquad
 \sum_{\theta,k}|c_{i,\theta,k}|^2\lesssim1.
\]
Here $\theta$ indexes the cubes, $k\in\mathbb Z^{n-1}$, and the outer
cutoff is one on the support of the corresponding partition function
and supported inside the period box. We initially set $u_i$ to
zero off $[-1,1]^{n-1}$. For large $R$ all enlarged cubes in use are
in $[-2,2]^{n-1}$. By orthogonality on each period box and bounded
overlap, the squared $L^2$ norm of the sum over any subset of indices
is at most a constant times the sum of the corresponding squared
coefficients.

Set $S=\lfloor R^{1/2-1/20}\rfloor$. On each subcube $Q$ of
$[0,1]^n$ of side $1/S$ retain those indices for which
\begin{equation}\label{packet}
 \left|d\Sigma_i(z_\theta)^\trans X+
                    \frac{2\pi k}{C_1 R\sigma}\right|\le 1/S
                   \quad\text{for some }X\in Q.
\end{equation}
For any discarded index the phase in the rescaled parameter has
gradient of size at least $cR^{1/20}$. Indeed, at the parameter
centre its size exceeds $R\sigma/S$, and on the parameter cube
its variation is $O(R\sigma^2)=O(1)$. Derivatives of orders
$2\le j\le512$ are $O_j(R\sigma^j)=O_j(1)$. With $N=500$,
integration by parts using the gradient divided by $i$ times
its squared norm uses derivatives through order at most $501$.
Each coefficient of this operator and its derivatives up to
order $N$ are bounded by a constant times the reciprocal of the
gradient length at the centre. Thus the integral before multiplication
by the coefficient is bounded by
\[
 C_N\sigma^{(n-1)/2}
 \left(1+\left|R\sigma\,d\Sigma_i(z_\theta)^\trans X+
                         2\pi k/C_1\right|\right)^{-N}.
\]
Cauchy--Schwarz and summation over the lattice tail in $k$ give
the desired decay. More precisely,
write $m=n-1$ and $b=R\sigma d\Sigma_i(z_\theta)^\trans X$.
Uniformly in $b$,
\[
 \sum_{k:\,|b+2\pi k/C_1|\ge cR^{1/20}}
    (1+|b+2\pi k/C_1|)^{-2N}\lesssim R^{(m-2N)/20}
\]
by summing in dyadic shells. There are $O(\sigma^{-m})$
parameter cubes, cancelling $\sigma^m$ in the squared estimate.
After taking the square root the discarded sum is
$O(R^{(m-2N)/40})=O(R^{-20})$ for both dimensions. The full
and retained factors are bounded by Cauchy--Schwarz. Subadditivity
of $q_n$ powers therefore costs $O(R^{-10})$ in the unit cube
integral, or $O(R^{-6})$ after multiplication by $R^n$.

For fixed $\theta,k$ the set in \eqref{packet} lies within $C_2/S$
of a line of family $i$. In fact deleting column $i$ of
$d\Sigma_i(z_\theta)^\trans$ gives a matrix close to the identity
and the deleted column is small. Setting the vector in
\eqref{packet} equal to zero gives the desired line. Give the line
weight $|c_{i,\theta,k}|^2$. If $u_{i,Q}$ denotes the sum of the
terms retained on $Q$, then $\|u_{i,Q}\|_2^2\le C n_i(Q)$.

Let $X_Q$ be the lower corner of $Q$. Write $X=X_Q+X'/S$ and
absorb $e^{iR X_Q\cdot\Sigma_i(z)}$ into $u_{i,Q}$. The amplitude
and the surfaces stay fixed and the new parameter is $R/S$.
The factor $S^{-n}$ from the change of variables cancels the
factor $S^n$ from $(R/S)^{-n}$. Using \eqref{tube} we obtain
\[
 \cB(R)\le C S^{\epsilon_1}\cB(R/S)+C R^{-6}.
\]
Choose $0<\epsilon_1<\epsilon$. For all sufficiently large $R$,
$CS^{\epsilon_1}\le S^\epsilon/2$, so induction yields
$\cB(R)\lesssim_\epsilon R^\epsilon$. Translating the cube of
integration only modulates the functions $u_i$.

\subsection{General normals}
Translate the spatial cube to the origin and write the integral
using $RX$ on the unit cube, with prefactor $R^n$. Fix
$\epsilon_1=\epsilon/2$ and then the slope tolerance $\epsilon_2$
in \eqref{tube} for the fixed line neighbourhood constant above.
Choose $0<c_\epsilon<1$ sufficiently small in terms of that
tolerance. Set $s=c_\epsilon D^{-8}$. Partition each parameter
support into disjoint measurable pieces of diameter at most
$c_\epsilon^2 D^{-11}$. There are at most
$C_\epsilon D^{11(n-1)}$ pieces per factor, by the unit cube
hypothesis.
For an $n$-tuple of nonempty pieces choose support points $z_{i,0}$.
Let $U$ have columns $N_i(z_{i,0})$, so $\|U^{-1}\|\lesssim D$.
Write $B_i=d\Sigma_i(z_{i,0})$. Row $i$ of $U^\trans B_i$ vanishes.
Deleting it leaves an invertible matrix with least singular value
at least $cD^{-2}$, by the bounds for $U$ and $B_i$. Its inverse
$V_i$ satisfies $U^\trans B_i V_i=P_i^\trans$.

In the integral on the unit cube with parameter $R$, put
$X=UX'$ and $z=z_{i,0}+sV_i z'$. Up to factors
of modulus one, the new parameter is $Rs$ and the surfaces are
\[
 \widetilde\Sigma_i(z')=s^{-1}U^\trans
   \big(\Sigma_i(z_{i,0}+sV_i z')-\Sigma_i(z_{i,0})\big).
\]
Their differentials at zero are $P_i^\trans$. Since
$\|U\|\le\sqrt n$, $\|V_i\|\le CD^2$ and
$\|V_i^{-1}\|\le CD$, the image of $[-2,2]^{n-1}$ stays within
$C sD^2<D^{-1}$ of $z_{i,0}$. For $2\le j\le512$ the chain rule gives
\[
 \|d^j\widetilde\Sigma_i\|
 \le \sqrt n\,D\,s^{j-1}(CD^2)^j
 \le C' sD^5 (CsD^2)^{j-2}.
\]
Taking $c_\epsilon$ small ensures that the second derivative is
as small as needed compared with $\epsilon_2$, and every higher
derivative through order $512$ is bounded by one. The first
derivative is thus close to $P_i^\trans$ throughout the cube.
Each transformed piece has diameter at most
$s^{-1}CD\,c_\epsilon^2D^{-11}\le C c_\epsilon D^{-2}$ and
contains zero in its closure, so $\vartheta$ equals one there.

Put $J_i=s^{n-1}|\det V_i|$. In the new variables, the density
$J_i u_i(z_{i,0}+sV_i z')$ restricted to the piece has norm
$J_i^{1/2}$ times the old $L^2$ norm on the piece. Both $J_i$ and
$J_i^{-1}$ are bounded by $C_\epsilon D^C$. The spatial Jacobian
is $|\det U|\le C$, and $\|U^{-1}\|\lesssim D$ gives a cover of
the transformed region by $O(D^n)$ unit cubes. On each, use the
normalized bound with parameter $Rs$ if $Rs\ge1$. Converting
$R^n$ to $(Rs)^n$ costs $s^{-n}$. The total factor for a tuple is
bounded by
\[
 C_\epsilon D^n s^{-n} \max(1,Rs)^\epsilon
                    \prod_i J_i^{q_n/2}
 \le C_\epsilon D^{C_\epsilon}R^\epsilon .
\]
For $Rs<1$ the displayed estimate follows from the trivial bound
and $R^n\le s^{-n}$. Subadditivity over tuples costs at most
$C_\epsilon D^{11n(n-1)}$, using the whole $L^2$ norm for each
piece. This proves \eqref{mult}. In particular its power of $D$
is fixed before the choices of $N_0$ in Section~\ref{sec:iterate}
and of $\sigma,\kappa$ in Section~\ref{sec:curves}.\hfill$\square$

\section*{AI usage}
We used ChatGPT 6.3 Astra for English-language editing and proofreading, as well as to explore possible approaches to parts of the proofs. The principal ideas underlying the results were suggested by ChatGPT 6.3 Astra. The authors developed, carefully verified, and rewrote all the mathematical arguments, simplifying most of the proofs in the process. The authors are responsible for this paper.

\begin{flushleft}

	\vspace{0.3cm}\textsc{Wenjuan Li\\
		School of Mathematics and Statistics, Northwestern Polytechnical University, 710129, Xi'an, People's Republic of China\\
		Email address:} liwj@nwpu.edu.cn

	\vspace{0.3cm}\textsc{Manli Song\\
			School of Mathematics and Statistics, Northwestern Polytechnical University, 710129, Xi'an, People's Republic of China\\
		Email address:} mlsong@nwpu.edu.cn
	
	\vspace{0.3cm}\textsc{Hongqiang Wang\\
			School of Mathematics and Statistics, Northwestern Polytechnical University, 710129, Xi'an, People's Republic of China\\
		Email address:} whq2023@mail.nwpu.edu.cn

	\vspace{0.3cm}\textsc{Huiju Wang\\
		School of Mathematics and Statistics, Henan University, 475000, Kaifeng, People's Republic of China\\
		Email address:} huijuwang@mail.nwpu.edu.cn
\end{flushleft}

\end{document}